\documentclass[11pt,a4paper]{article}

\usepackage[margin=25mm]{geometry}
\usepackage{amsmath,amssymb,amsthm}
\usepackage[numbers,sort&compress]{natbib}
\usepackage[hidelinks]{hyperref}
\allowdisplaybreaks[2]
\numberwithin{equation}{section}
\newcommand{\QH}{\mathsf{G}(\mathbb{H}^n)}

\newtheorem{mthm}{Theorem}[section]
\newtheorem{mlmm}[mthm]{Lemma}
\newtheorem{mprop}[mthm]{Proposition}

\title{Positive entire solutions of Yamabe equations on the quaternionic Heisenberg group}
\author{
  Jungang Li
  \and
  Binyan Shi
}
\begin{document}

\maketitle

\begin{abstract}
We classify the smooth positive entire solutions of the critical quaternionic
contact Yamabe equation on the quaternionic Heisenberg group
$\QH=\mathbb H^n\times\Im\mathbb H$, $n\ge1$,
\begin{equation*}
   -\Delta_b u=u^p,\qquad u>0,\qquad p=\frac{Q+2}{Q-2},
\end{equation*}
where $\Delta_b$ is the horizontal sub-Laplacian and $Q=4n+6$ is the
homogeneous dimension. Up to left translation and dilation, every such
solution is the standard bubble
\begin{equation*}
 \left[\frac{16n(n+1)}{(1+|x|^2)^2+|t|^2}\right]^{n+1},
\end{equation*}
without any assumption of decay or finite energy. Our proof of this
classification, which appears in the work of Ivanov, Minchev, and
Vassilev~\cite{APDE}, combines a divergence identity
of Jerison--Lee type with an isolation theorem for bubbles. We prove
isolation by studying the convex remainder after linearization on the
sphere. We then use isolation to improve the growth bound for the
critical integral iteratively and to rule out unbounded solutions.
\end{abstract}


\section{Introduction}
\label{sec:introduction}

The standard bubbles on the quaternionic Heisenberg group are extremals
for the sharp Folland--Stein inequality. Does every positive entire solution of
the corresponding Euler--Lagrange equation arise in this way, even
when its energy is not known to be finite?

Let $n\ge1$. The quaternionic Heisenberg group
$\QH=\mathbb H^n\times\Im\mathbb H$ is the flat model of quaternionic
contact (qc) geometry. Its homogeneous dimension is $Q=4n+6$. With
$\Delta_b$ denoting the horizontal sub-Laplacian, the critical qc Yamabe
equation in our normalization is
\begin{equation}\label{e:pde}
 -\Delta_b u=u^p,\qquad u>0,\qquad p=\frac{Q+2}{Q-2}.
\end{equation}
Left translations and dilations of a single solution give the standard
bubbles
\begin{equation}\label{e:finalbubble}
 U_{a,\lambda}(\xi)=
 \left[\frac{16n(n+1)\lambda^2}{(\lambda^2+|y|^2)^2+|\tau|^2}\right]^{n+1},
\end{equation}
where $a\in\QH$ is the center, $\lambda>0$ is the scale, and
$(y,\tau)=a^{-1}\circ\xi$. We write
$\mathcal B=\{U_{a,\lambda}:a\in\QH,\ \lambda>0\}$.

\begin{mthm}\label{thm:intro-classification}
Let $n\ge1$. If $u$ is a smooth positive solution of \eqref{e:pde} on
all of $\QH$, then $u=U_{a,\lambda}$ for some $a\in\QH$ and $\lambda>0$.
In particular, $u$ is bounded and belongs to $L^{2Q/(Q-2)}(\QH)$.
\end{mthm}

This classification appears in the work of Ivanov, Minchev, and
Vassilev~\cite[Corollary~1.2]{APDE} on the qc Yamabe problem.
The Cayley transform identifies $\QH$ with the sphere minus one point.
Without an a priori condition at infinity, the behavior of the transformed
solution at that point is part of the problem. Our proof starts on the
group and uses the equation itself to control this behavior. In particular,
we assume neither pointwise decay nor finite energy.

Aubin~\cite{Aubin} and Talenti~\cite{Talenti} determined the sharp constant and the extremals for the
Euclidean $L^2$ Sobolev inequality. For $n\ge 3$, write
$|\mathbb S^n|$ for the volume of the unit round sphere. The sharp inequality
on $\dot H^1(\mathbb R^n)$ is
\begin{equation}
  \|\nabla u\|_2^2
  \ge S_n\|u\|_{2n/(n-2)}^2,\qquad
  S_n=\frac{n(n-2)}{4}\,|\mathbb S^n|^{2/n}.
\end{equation}
The nonzero real extremals are precisely the functions
\begin{equation}
  u(x)=c\left(\frac{\lambda}{\lambda^2+|x-x_0|^2}\right)^{(n-2)/2},
  \qquad c\ne 0,\quad \lambda>0,\quad x_0\in\mathbb R^n .
\end{equation}
With $c=[n(n-2)]^{(n-2)/4}$, these functions solve the normalized
Euler--Lagrange equation
\begin{equation}\label{e:toy}
  -\Delta u=u^{(n+2)/(n-2)},\qquad u>0\quad\text{in }\mathbb R^n .
\end{equation}
This is the Euclidean Yamabe equation. It prescribes constant scalar
curvature for the conformal metric $u^{4/(n-2)}g_{\mathrm{Eucl}}$.

Do these bubbles exhaust the positive entire solutions of \eqref{e:toy}?
Gidas, Ni, and Nirenberg~\cite{GNN1979,GNN1981} developed the moving plane method for semilinear
elliptic equations and obtained radial symmetry for positive solutions of
\eqref{e:toy} with suitable decay at infinity.
Using a refinement of the reflection argument, Caffarelli, Gidas, and Spruck~\cite[Corollary~8.2]{CGS}
proved that every positive entire solution is a bubble, with no decay or
integrability assumption.
Chen and Li~\cite{ChenLi} gave another proof by combining Kelvin inversion with moving
planes. For the subcritical equation $-\Delta u=u^q$ with
$1<q<(n+2)/(n-2)$, Gidas and Spruck~\cite{GidasSpruck} proved that no positive entire solution
exists.

Li and Zhu~\cite{LiZhu} classified solutions of critical boundary problems on the
Euclidean half-space by moving spheres, comparing a solution with its
Kelvin transforms about spheres of varying radius.
Li and Zhang~\cite{LiZhang} gave a moving-spheres proof of the whole-space classification
for \eqref{e:toy}. In the nonlocal setting, Chen, Li, and Ou~\cite{ChenLiOu}
developed the integral form of moving planes and classified positive
regular solutions of the critical Riesz-potential equation associated
with the fractional Laplacian. Chen, Li, and Li~\cite[Theorem~4]{ChenLiLi} later
applied moving planes directly to the fractional Laplacian, proving
radial symmetry in the critical case and nonexistence in the subcritical
case for the fractional Lane--Emden equation. Recent examples include the
moving-plane Liouville theorems of Cheng and Xu~\cite{ChengXu} for fully nonlinear
fractional equations in a half-space and the direct moving-spheres theorem
of Li, Xu, Yang, and Zhuo~\cite{LiXuYangZhuo}, which gives critical bubble classification
and subcritical nonexistence for fractional power nonlinearities in
$\mathbb R^n$.

Differential identities give another approach to rigidity. Obata~\cite{Obata}
used an integrated identity in his uniqueness theorem for constant-scalar-curvature
metrics conformal to an Einstein metric on a closed manifold. The identity
forces the trace-free Ricci tensor of the conformal metric to vanish.
Bidaut-V\'eron and V\'eron~\cite{BidautVeronVeron} used identities of Bochner type to prove
rigidity for semilinear equations on compact manifolds and to study
the asymptotics of Euclidean Emden equations.
Serrin and Zou~\cite{SerrinZou} developed divergence identities and integral estimates
for subcritical Liouville theorems for quasilinear equations.
In the critical Euclidean case, Sun and Han~\cite{SunHan} combined a divergence identity
involving a trace-free second-order tensor with cutoff estimates to
recover the entire classification.

Ma, Ou, and Wu~\cite{MaOuWu} used the method of invariant tensors and dimensional
analysis to construct divergence identities, recovering the
Jerison--Lee identities on the Heisenberg group.
Ma and Wu~\cite{MaWuInvariant} described how the same procedure applies to semilinear
elliptic and subelliptic equations.

The Heisenberg group provides the closest precedent for our argument.
Folland and Stein~\cite{FollandStein1974} established the Sobolev
embedding on this group in their study of the tangential
Cauchy--Riemann complex. In their work on the CR Yamabe
problem, Jerison and Lee~\cite{JerisonLee1987,JerisonLee} related
the sharp $L^2$ inequality to the rigidity of contact forms of
constant Tanaka--Webster scalar curvature on the standard CR sphere.

In this discussion of the CR case only, $\mathbb H^n$ denotes the
Heisenberg group $\mathbb C^n\times\mathbb R$. We use Lebesgue measure
$d\xi=dz\,dt$ and write $\nabla_{\mathbb H}$ for the horizontal
gradient with respect to the real frame
$\partial_{x_j}+2y_j\partial_t$, $\partial_{y_j}-2x_j\partial_t$, where
$z_j=x_j+\mathrm i y_j$. With $4\Delta_b$ equal to the sum of squares of
these fields, the normalized CR Yamabe equation is
\begin{equation}\label{e:CR}
  -4\Delta_b u=n^2u^{(n+2)/n},\qquad u>0\quad\text{in }\mathbb H^n .
\end{equation}

\begin{mthm}[Jerison--Lee~{\cite{JerisonLee}}]\label{thm:intro-JerisonLee}
Let $n\ge1$. Every contact form on $S^{2n+1}$ that is conformal to
the standard contact form and has constant Tanaka--Webster scalar
curvature is a positive constant multiple of the pullback of the
standard form by a CR automorphism.

In the normalization above, the sharp Sobolev inequality on $\mathbb H^n$ is
\[
  \|\nabla_{\mathbb H}u\|_2^2\ge
  \frac{4\pi n^2}{(2^{2n}n!)^{1/(n+1)}}\,\|u\|_{2+2/n}^2 .
\]
It holds on the completion of $C_c^\infty(\mathbb H^n)$ in the horizontal
gradient norm. Its nonzero extremals are constant multiples of translates
and dilates of
\[
  U_0(z,t)=2^n\bigl((1+|z|^2)^2+t^2\bigr)^{-n/2}.
\]
Every positive solution of \eqref{e:CR} in $L^{2+2/n}(\mathbb H^n)$
is obtained from $U_0$ by a left translation and a critical dilation.
\end{mthm}

Subsequently Frank and Lieb determined the sharp constant and all extremals for the
Hardy--Littlewood--Sobolev inequality on $\mathbb H^n$.

\begin{mthm}[Frank--Lieb~{\cite{FrankLiebHeisenberg}}]
Let $Q_{\mathbb H}=2n+2$, $0<\lambda<Q_{\mathbb H}$, and
$p_\lambda=2Q_{\mathbb H}/(2Q_{\mathbb H}-\lambda)$. Let
$\rho(z,t)=(|z|^4+t^2)^{1/4}$ be the Kor\'anyi distance. For all
$f,g\in L^{p_\lambda}(\mathbb H^n)$,
\[
  \left|\iint_{\mathbb H^n\times\mathbb H^n}
  \frac{\overline{f(\xi)}\,g(\eta)}{\rho(\eta^{-1}\xi)^\lambda}
  \,d\xi\,d\eta\right|
  \le C_{n,\lambda}\|f\|_{p_\lambda}\|g\|_{p_\lambda},
\]
where the sharp constant is
\[
  C_{n,\lambda}=
  \left(\frac{\pi^{n+1}}{2^{n-1}n!}\right)^{\lambda/Q_{\mathbb H}}
  \frac{n!\,\Gamma((Q_{\mathbb H}-\lambda)/2)}
       {\Gamma((2Q_{\mathbb H}-\lambda)/4)^2}.
\]
For nonzero $f$ and $g$, equality holds if and only if both are
constant multiples of the same left translate and dilate of
\[
  H_\lambda(z,t)=\bigl((1+|z|^2)^2+t^2\bigr)^{-(2Q_{\mathbb H}-\lambda)/4}.
\]
\end{mthm}

For $\lambda=Q_{\mathbb H}-2$, duality recovers the sharp Sobolev
inequality of Jerison and Lee. More recently Hang and
Wang~\cite{HangWangHLS} gave a shorter proof of the HLS inequality
using the second variation of subcritical functionals.

On an arbitrary Carnot group $G$ of homogeneous dimension $Q_G$,
Vassilev~\cite{Vassilev2006} prove that the sharp Folland--Stein inequality admits extremals
for every $1<r<Q_G$, with critical exponent $rQ_G/(Q_G-r)$.
On groups of Iwasawa type, Garofalo and
Vassilev~\cite{GarofaloVassilev2001} , assuming radical symmetry property, determined the
sharp $L^2$ constant and the extremals in the horizontal variables after a left translation.

On closed strictly pseudoconvex CR manifolds, sharp Sobolev inequalities
are closely tied to rigidity of the corresponding Euler--Lagrange
equations. X.~Wang~\cite{WangJerisonLee} extended the Jerison--Lee
identity and uniqueness theorem to Einstein pseudohermitian manifolds.
He later proved a rigidity theorem at the critical exponent and
conjectured its subcritical analogue for torsion-free pseudohermitian
manifolds with a positive lower bound on the Webster Ricci
curvature~\cite{WangCRRevisited}. Ma, Ou, and
Wu~\cite{MaOuWuCR} developed a invariant tensor method to prove the above conjecture and obtain a 
Liouville-type theorem for the sharp Folland--Stein
inequality for $2<q<2+2/n$.

Returning to $\mathbb H^n$, the following question arises naturally: can one remove the assumption
$u\in L^{2+2/n}(\mathbb{H}^n)$
in Theorem \ref{thm:intro-JerisonLee}? Birindelli and Prajapat~\cite{BirindelliPrajapat} adapted the method
of moving planes to prove nonexistence of positive cylindrical
solutions in the subcritical case. For the related integral equation,
Prajapat and Varghese~\cite{PrajapatVarghese} used the HLS inequality
to compare reflected solutions. They stated a classification for \eqref{e:CR}.
C.~Liu~\cite{CongwenLiuSpheres} proposed a moving-spheres approach
to the same problem using a modified CR inversion.

The first unconditional result is due to Catino--Y.~Y.~Li--Monticelli--Roncoroni~\cite{CatinoLiMonticelliRoncoroni}.
They obtain the complete classification for $n=1$. Moreover, with some pointwise decay assumptions, the obtain classification
for $n\ge 2$. More precisely, there result reads as followings.
\begin{mthm}
Let $n\ge1$ and let $u$ be a positive entire solution of \eqref{e:CR}.
If $n\ge2$, assume in addition that for some $C>0$,
\[
  u(\xi)\le \frac{C}{1+\rho(\xi)^n}
  \qquad\text{for all }\xi\in\mathbb H^n.
\]
Then $u$ is obtained from $U_0$ by a left translation and a critical dilation.
\end{mthm}

For the case $n\ge 2$ Flynn and V\'etois~\cite{FlynnV} obtain the classification result with different assumptions.
\begin{mthm}
Let $n\ge2$ and let $u$ be a positive entire solution of \eqref{e:CR}.
Suppose that for some $C>0$ either
\[
  u(\xi)\le C\rho(\xi)^{-(n-2)}
  \qquad\text{for all }\xi\in\mathbb H^n\setminus\{0\},
\]
or, for some $q\in\bigl((2n+1)/n,(2n+2)/n\bigr]$,
\[
  \int_{B_R(0)}u^q\,d\xi\le CR^2
  \qquad\text{for all }R>1,
  \qquad B_R(0)=\{\xi\in\mathbb H^n:\rho(\xi)<R\}.
\]
Then $u$ is obtained from $U_0$ by a left translation and a critical dilation.
\end{mthm}

For $n\ge2$, J.~Li~\cite{Li} and J.-H.~Li, Y.-L.~Liu, and
Ma~\cite{LiLiuMaCR} independently obtained the unconditional classification.
Both proofs use the Green representation and the Jerison--Lee
identity. J.~Li uses a convex deficit and a nonlinear barycenter
identity to isolate the bubbles, while J.-H.~Li, Y.-L.~Liu, and Ma
combine a dilation identity with a decomposition of the solution
at the scales of concentration.
With the help of these classification results, Qiang, Z.~Tang, and
H.~Wang~\cite{QiangTangWangI} recently established a priori estimates
and compactness for the CR Nirenberg problem on the standard sphere
under weighted flatness assumptions. In a subsequent
paper~\cite{QiangTangWangII}, they obtained existence results and
a Leray--Schauder degree formula.

In contrast to the rich literature in the Euclidean and CR settings, the results
in the quaternionic contact setting is much limited.
The standard $3$-Sasakian
sphere $S^{4n+3}$ is the boundary of quaternionic hyperbolic space,
and the Cayley transform is a qc conformal equivalence between the
punctured sphere and $\QH$. Pansu~\cite{Pansu} used the
Carnot--Carath\'eodory geometry of this boundary to prove rigidity
of quasi-isometries of quaternionic hyperbolic space.
Biquard~\cite{Biquard} introduced qc structures on general manifolds
in his study of conformal infinity for asymptotically symmetric
Einstein metrics.

On a qc manifold of dimension $4n+3$, the horizontal distribution
$H$ is locally the common kernel of three one-forms
$\eta_1,\eta_2,\eta_3$. A compatible horizontal metric $g$ satisfies
$d\eta_s(X,Y)=2g(I_sX,Y)$ for $X,Y\in H$, where $I_1,I_2,I_3$
satisfy the quaternionic relations. Rotating the triple and rescaling
it by a common positive factor preserve the qc conformal structure.
Once a scale is fixed, the Biquard connection $\nabla$ preserves $g$,
the quaternionic structure, and the splitting into horizontal and Reeb
directions. In dimension seven, Duchemin's integrability
condition~\cite{Duchemin} ensures the existence of the three compatible
Reeb fields. On $\QH$, the operator in \eqref{e:pde} is the horizontal
trace of the Biquard Hessian,
\begin{equation}
  \Delta_b u=\operatorname{tr}_{H}(\nabla du).
\end{equation}

On a compact qc manifold, the Yamabe problem asks for a representative
of constant qc scalar curvature in a given qc conformal class.
W.~Wang~\cite{WangQcYamabe} proved existence when the qc Yamabe
constant is strictly less than that of the standard sphere.
Ivanov and Vassilev~\cite{IVCurvature} introduced the qc conformal
curvature tensor $W^{qc}$ and showed that its vanishing characterizes
local qc conformal equivalence to the sphere. Ivanov and
Petkov~\cite{IvanovPetkov} established the strict inequality in
Wang's theorem whenever $W^{qc}$ is nonzero somewhere, thus settling
existence on compact qc manifolds that are not locally spherical.

On the sphere the key question is unique up to scale and qc conformal
automorphisms. A key question is whether a solution necessarily
defines a qc-Einstein structure. 
Ivanov, Minchev, and Vassilev~\cite{IMVMemoirs} related this question
to the torsion $T$ of the Biquard connection. For a vertical vector
$\xi$, the endomorphism $T_\xi=T(\xi,\cdot)|_H$ is encoded by two
symmetric trace-free tensors $T^0$ and $U$. The qc-Einstein condition
is equivalent to $T^0=U=0$. In dimension seven, $U$ vanishes
identically. The authors derived the qc conformal transformation laws
for these tensors and classified all qc-Einstein structures conformal
to the standard structure on $\QH$. On the sphere they classified
solutions for which the vertical distribution of the new structure
is integrable.

In dimension seven, Ivanov, Minchev, and Vassilev~\cite{IMV10}
removed the integrability assumption by deriving a divergence identity
that forces the torsion endomorphisms to vanish. This yielded the full
classification on $S^7$. In a preprint circulated in 2015 and later
published as~\cite{APDE}, they extended the identity to all dimensions.
They proved uniqueness up to scale on compact locally $3$-Sasakian
manifolds other than the standard sphere and classified all solutions
on the sphere up to scale and qc conformal automorphisms. The survey
of Ivanov and Vassilev~\cite{IVsurvey} relates this result to the first
eigenvalue of the qc sub-Laplacian. Their monograph~\cite{IVBook}
discusses the connection between the qc Yamabe problem and sharp
Sobolev inequalities.

Two local results will be useful in the proof of rigidity below.
Ivanov, Minchev, and Vassilev~\cite[Appendix, Theorem~6.1]{IMVHypersurfaces}
showed that every qc-conformally flat qc-Einstein structure of positive
qc scalar curvature is locally qc homothetic to the standard sphere.
On the flat model, the conformal mapping theorem of Cowling and
Ottazzi~\cite{CowlingOttazzi} identifies conformal maps on connected
open subsets of $\QH$ with restrictions of the boundary action of
$\operatorname{PSp}(n+1,1)$. In related work on scalar-positive
spherical qc manifolds, Shi and Wang~\cite{ShiWang} studied the Green
function of the qc Yamabe operator. For quotients associated with
convex cocompact subgroups of $\operatorname{Sp}(n+1,1)$, they related
the sign of the qc scalar curvature of their metric to the critical
exponent of the subgroup.

The analytic study of \eqref{e:pde} fits into the theory of critical
equations on groups of Heisenberg type. Kaplan~\cite{Kaplan} found an
explicit fundamental solution for the sub-Laplacian on these groups.
Garofalo and Vassilev~\cite{GarofaloVassilev2000,GarofaloVassilev2001}
constructed the corresponding bubbles and studied the Kelvin transform
on groups of Iwasawa type. They conjectured that the bubbles exhaust
the positive finite-energy solutions on groups of Heisenberg type.
Their classification under partial symmetry applies in particular
to $\QH$.

From the classification on $S^7$, Ivanov, Minchev, and
Vassilev~\cite{IMV10} deduced the sharp Sobolev inequality and all its
nonnegative extremals on the seven-dimensional quaternionic
Heisenberg group. In arbitrary dimension, they used a center-of-mass argument~\cite{IMV2012}
to determine the best constant $S_2$ and all nonnegative
extremals in the Folland--Stein inequality
\begin{equation}
  \left(\int_{\QH}|u|^{2^*}\right)^{2/2^*}
  \le S_2\int_{\QH}|\nabla_b u|^2,\qquad 2^*=\frac{2Q}{Q-2}.
\end{equation}
The nonzero nonnegative extremals are precisely the positive multiples
of the bubbles in \eqref{e:finalbubble}. After normalization, their
Euler--Lagrange equation is \eqref{e:pde}. Christ, Liu, and
Zhang~\cite{ChristLiuZhang} proved the sharp Hardy--Littlewood--Sobolev
inequalities on $\QH$ for $4\le\lambda<Q$, determined all equality
cases, and obtained the dual Sobolev inequalities. Via the Cayley
transform, the sphere theorem of Ivanov, Minchev, and
Vassilev~\cite{APDE} gives the classification of positive finite-energy
solutions of \eqref{e:pde}.

On general groups of Heisenberg type, Q.~Yang~\cite{QYangHType}
determined the sharp $L^2$ Folland--Stein constant.
Z.~Yang~\cite{ZYangStability} classified the extremals, proved a
quantitative stability estimate, and identified the finite-energy
kernel of the linearized equation at a bubble as the span of the
translation and dilation derivatives.

A natural question is to obtain unconditional condition classification of~\eqref{e:pde}. The key ingredient is to obtain a 
quaternionic analogue of Jerison-Lee type identity, which serves as the main inovation of the present paper.
\begin{mthm}
For every smooth positive entire solution $u$ of \eqref{e:pde} and
every $\lambda\in\mathbb R$,
\begin{equation}\label{eq:introID}
 {\operatorname{div}\mathcal J_\lambda
 =|\mathsf D|^2+|\mathsf E|^2
 +\frac{n\,u^{-p-1}}{8(n+1)}|\mathsf C|^2
 +\frac{4n\,u^{-p-1}}{n+1}\mathsf Q_\lambda,}
\end{equation}
where the horizontal vector field $\mathcal J_\lambda$, the tensors
$\mathsf D,\mathsf E,\mathsf C$, and the quadratic form
$\mathsf Q_\lambda$ are defined in Theorem~\ref{thm:sos}.
The tensors $\mathsf D$ and $\mathsf E$ vanish identically if and
only if $u$ is a standard bubble.
\end{mthm}

The first two squares in \eqref{eq:introID} have a geometric meaning.
Set $w=u^{1-p}$ and $\widehat\eta=(2w)^{-1}\eta_0$, where $\eta_0$
is the standard qc contact form on $\QH$. In the flat horizontal
frame, the two components of the Biquard torsion endomorphisms of
$\widehat\eta$ are
\[
 \widehat T^0=-\frac{p-1}{u}\,\mathsf D,\qquad
 \widehat U=-\frac{p-1}{2u}\,\mathsf E .
\]
Thus $\mathsf D=\mathsf E=0$ precisely when $\widehat\eta$ is
qc-Einstein. In dimension seven, $\widehat U$ vanishes identically.

We derive \eqref{eq:introID} on the group by the invariant tensor
method of Ma, Ou, and Wu~\cite{MaOuWu,MaOuWuCR}. Guided by the torsion
formulas of Ivanov, Minchev, and Vassilev~\cite{IMVMemoirs,APDE},
we split the trace-free part of the symmetrized horizontal Hessian
using the complementary orthogonal projections $P_-$ and $P_3$
associated with the quaternionic structure. The two components
require different gradient corrections. These corrections give
$\mathsf D$ and $\mathsf E$, respectively.

The paper is organized as follows. In Section~\ref{sec:preliminaries}, we recall the geometry of $\QH$ and
establish the Green--Riesz representation, a Morrey bound, and a
reciprocity identity for solutions and bubbles. In Section~\ref{sec:identity}, we derive the divergence identity
\eqref{eq:introID} and use cut-off functions to obtain an annular estimate.
In Section~\ref{s:qcisolation}, we prove that the family of standard
bubbles is isolated among positive entire solutions and characterize
its members by the vanishing of $\mathsf D$ and $\mathsf E$.
Finally, in Section~\ref{s:descent}, we use defect quantization to
lower the energy growth exponent iteratively and complete the proof
of Theorem~\ref{thm:intro-classification}.

\section{Preliminaries}\label{sec:preliminaries}

\subsection{The quaternionic Heisenberg group}
Write $\xi=(x,t)\in\QH$, where $x=(x_1,\ldots,x_n)$ and
$x_j=x_{0,j}+\boldsymbol {i} x_{1,j}+\boldsymbol {j} x_{2,j}+\boldsymbol {k} x_{3,j}$
for $1\le j\le n$. A Greek subscript in $x_\alpha$ refers to a real
coordinate of $x$. We sum over repeated Greek indices from $1$ to
$4n$. Central indices $s,t$ range over $\{1,2,3\}$, and we indicate
sums over these indices explicitly.

The matrices $J_1,J_2,J_3$ represent left multiplication by the three
imaginary quaternionic units. Each is block diagonal with $n$ identical
blocks. On a single quaternion the matrices are
\[
 J_1=\begin{pmatrix}0&-1&0&0\\1&0&0&0\\0&0&0&-1\\0&0&1&0\end{pmatrix},\qquad
 J_2=\begin{pmatrix}0&0&-1&0\\0&0&0&1\\1&0&0&0\\0&-1&0&0\end{pmatrix},
 \qquad J_3=J_1J_2 .
\]
For every cyclic permutation $(s,t,l)$ of $(1,2,3)$, we have
$J_s^{\mathsf T}=-J_s$, $J_s^2=-I$, and $J_sJ_t=J_l=-J_tJ_s$.
Their Frobenius inner products satisfy $\langle J_s,J_t\rangle=4n\delta_{st}$.

We take the group law to be
\[
(x,t)\circ (y,r):=(x+y,t+r+2\Im \sum_{j=1}^n x_j\bar y_j).
\]
With this convention, the left-invariant horizontal and central fields are
\[
 X_\alpha=\partial_{x_\alpha}-2\sum_{s=1}^3(J_sx)_\alpha\partial_{t_s},\qquad
 Z_s=2\partial_{t_s}.
\]
The Lie brackets are
\begin{equation}\label{eq:brackets}
[X_\alpha,X_\beta]=2\sum_s(J_s)_{\alpha\beta}Z_s,\qquad
[X_\alpha,Z_s]=[Z_s,Z_t]=0.
\end{equation}
All these fields have zero divergence with respect to the Haar measure
$d\xi=dx\,dt$, which we use throughout.

We write $\Delta_b=\sum_\alpha X_\alpha^2$ for the horizontal
sub-Laplacian and $\nabla_b f=(X_\alpha f)_\alpha$ for the horizontal
gradient. For a horizontal matrix field $M$, we take the divergence
in the first index, so that $\operatorname{div}M$ is the column vector
\[
 (\operatorname{div}M)_\beta=X_\alpha M_{\alpha \beta}.
\]

For a smooth function $u$, the ordered horizontal Hessian has entries
$(\nabla_b^2 u)_{\alpha\beta}=X_\alpha X_\beta u$. Our conventions are
\[
 \begin{aligned}
 (\nabla_b^2 u)^{\mathrm{sym}}
 &=\tfrac12\bigl(\nabla_b^2 u+(\nabla_b^2 u)^{\mathsf T}\bigr),&
 (\nabla_b^2 u)^{\mathrm{skew}}
 &=\tfrac12\bigl(\nabla_b^2 u-(\nabla_b^2 u)^{\mathsf T}\bigr),\\
 \mathring M&=M-\tfrac{\operatorname{tr}M}{4n}I,&
 (\nabla_b u\otimes\nabla_b u)_{\alpha\beta}
 &=(X_\alpha u)(X_\beta u).
 \end{aligned}
\]
For a horizontal vector field $V$, $\operatorname{div}V=X_\alpha V_\alpha$.
Vector and tensor norms come from the horizontal orthonormal frame.

\subsection{Dilations, distance, and bubbles}

Let $\delta_\mu(x,t)=(\mu x,\mu^2t)$ for $\mu>0$, and write
\[
 \rho(x,t)=(|x|^4+|t|^2)^{1/4},\qquad d(\xi,\eta)=\rho(\xi^{-1}\circ\eta).
\]
If $\xi=(x,t)$ and $\eta=(y,r)$, then
\[
 \rho(\xi\circ\eta)^2
 =\left|(|x|^2+t)+(|y|^2+r)+2\sum_{j=1}^n x_j\bar y_j\right|
 \le (\rho(\xi)+\rho(\eta))^2.
\]
Together with $\rho(\xi^{-1})=\rho(\xi)$, this inequality shows that
$d$ is a left-invariant homogeneous distance. We write
\begin{equation}
  B_R(a):=\{(x,t):d((x,t),a)<R\}.
\end{equation}

Let $e$ denote the group identity and set $B_R=B_R(e)$. By homogeneity,
$|B_R(a)|=|B_1|R^Q$. For $a\in\QH$ and $\mu>0$, define
\[
 T_{a,\mu}u(\xi)=\mu^{2n+2} u(a\circ\delta_\mu\xi).
\]
Horizontal and central derivatives have homogeneous degrees one and
two, respectively. In particular, $T_{a,\mu}$ preserves \eqref{e:pde}.
We write $U_0=U_{e,1}$ for the standard bubble on $\QH$. Substitution
in \eqref{e:finalbubble} gives the action on the bubble family,
\begin{equation}\label{e:bubbleaction}
 T_{a,\mu}U_{b,\lambda}=U_{\delta_{1/\mu}(a^{-1}\circ b),\,\lambda/\mu}.
\end{equation}

\subsection{Subelliptic preliminaries}\label{s:subelliptic}

We record the analytic results we need in our normalization. They follow
from the work of H\"ormander~\cite[Theorem~1.1]{Hormander},
Kaplan~\cite[Theorem~2]{Kaplan}, Bony~\cite[Theorems~5.2, 6.1, and~7.2]{Bony},
and Folland~\cite[Corollary~4.13 and Theorems~5.13--5.14]{Folland}.

\begin{mthm}\label{t:sub-hypo}
Let $Y_0,\ldots,Y_\ell$ be smooth real vector fields on an open set $\Omega$ of a smooth manifold, and let $c\in C^\infty(\Omega)$. Suppose the fields and their iterated Lie brackets span the tangent space at every point. For every $v\in\mathcal D'(\Omega)$,
\[
 \left(\sum_{i=1}^{\ell}Y_i^2+Y_0+c\right)v\in C^\infty(\Omega)
 \quad\Longrightarrow\quad v\in C^\infty(\Omega).
\]
In particular, this applies to $\Delta_b$ on $\QH$, where
$\partial_{t_s}=(16n)^{-1}(J_s)_{\alpha\beta}[X_\alpha,X_\beta]$.
\end{mthm}

\begin{mthm}\label{t:sub-kernel}
In the central coordinates $z=t/4$, Kaplan's gauge $(|x|^4+16|z|^2)^{1/4}$ equals $\rho$. With Haar measure $d\xi=dx\,dt$, the fundamental solution of $-\Delta_b$ on $\QH$ has the normalization
\begin{equation}\label{e:gamma}
 \Gamma(\xi)=c_n\rho(\xi)^{2-Q},\qquad -\Delta_b\Gamma=\delta_e,\qquad c_n>0 .
\end{equation}
For each $\eta\in\QH$, the translate $\Gamma_\eta(\xi)=\Gamma(\eta^{-1}\circ\xi)$ is smooth away from $\eta$ and satisfies $-\Delta_b\Gamma_\eta=\delta_\eta$ in distributions. For $\xi\ne\eta$ one has $\Gamma_\eta(\xi)=\Gamma_\xi(\eta)>0$, and for every $R>0$,
\[
 \int_{B_R(\eta)}\Gamma_\eta(\xi)\,d\xi
   = R^2\int_{B_1(e)}\Gamma(\xi)\,d\xi <\infty .
\]
\end{mthm}

\begin{mthm}\label{t:sub-harnack}
Let $a\in\QH$ and $R>0$. If $v$ is positive and $\Delta_b$-harmonic
on $B_{2R}(a)$, then
\[
 \sup_{B_R(a)} v\le C_n\inf_{B_R(a)} v .
\]
For each word $I=(i_1,\ldots,i_k)$ in the horizontal indices, with $X^I=X_{i_1}\cdots X_{i_k}$,
\[
 \sup_{B_R(a)}|X^I v|\le C_{n,k} R^{-k} v(a).
\]
The constants are independent of $a$, $R$ and $v$.
\end{mthm}

\begin{mthm}\label{t:sub-dirichlet}
Let $D\Subset\QH$ be a domain. Assume that at every $\zeta\in\partial D$ there is an exterior Euclidean tangent ball with normal $\nu$ at $\zeta$ satisfying
$\sum_{\alpha=1}^{4n}\langle X_\alpha(\zeta),\nu\rangle^2>0$.
For every $f\in C(\overline D)$ and $\varphi\in C(\partial D)$,
there is a unique $v\in C(\overline D)$ satisfying $-\Delta_b v=f$
in distributions on $D$ and $v=\varphi$ on $\partial D$. The solution
preserves the ordering of the source and boundary data. For $\varphi=0$,
it has the representation
\[
 v(\xi)=\int_D G_D(\xi,\eta) f(\eta)\,d\eta ,
\]
where $G_D$ is symmetric and nonnegative. For fixed $\eta\in D$, $G_D(\cdot,\eta)$ is $\Gamma_\eta$ minus the harmonic extension of $\Gamma_\eta|_{\partial D}$. If $D_1\subset D_2$ both satisfy the stated condition, then $G_{D_1}\le G_{D_2}$ off the diagonal in $D_1\times D_1$.
\end{mthm}

\begin{mthm}\label{t:sub-potential}
For $f\in C_c^\infty(\QH)$, let
$(f*\Gamma)(\xi)=\int_{\QH}f(\eta)\Gamma_\eta(\xi)\,d\eta$.
It satisfies $-\Delta_b(f*\Gamma)=f$ and
\[
 \|f*\Gamma\|_{C_b^{0,1/2}}
 \le C_n\bigl(\|f\|_{L^2}+\|f\|_{L^{2Q/3}}\bigr).
\]
For each integer $k\ge0$ one also has
\[
 \|f*\Gamma\|_{C_b^{k+2,1/2}}
 \le C_{n,k}\left(\|f\|_{C_b^{k,1/2}}
                  +\sum_{|I|\le k}\|X^I f\|_{L^2}\right).
\]
All norms are on $\QH$. The $C_b^{k,1/2}$ norm is the sum of the supremum norms of the ordered horizontal derivatives through order $k$ and the $1/2$-H\"older seminorms, with respect to $d$, of the derivatives of order $k$. The empty word acts as the identity.
\end{mthm}

\subsection{Green--Riesz representation and the Morrey bound}

We derive an integral representation of $u$ without imposing any
condition at infinity. The representation gives both a Morrey bound
and a uniform estimate for the tail of the potential.

\begin{mthm}\label{t:riesz}
Every smooth positive entire solution of \eqref{e:pde} satisfies
\begin{equation}\label{e:riesz}
 u(\xi)=\int_{\QH}\Gamma(\eta^{-1}\circ\xi)u(\eta)^p\,d\eta.
\end{equation}
The integral is finite for every $\xi\in\QH$. Conversely, every smooth
positive function satisfying \eqref{e:riesz} solves \eqref{e:pde}.
\end{mthm}
\begin{proof}

Exhaust $\QH$ by nested dilates $D_j$ of a small parallelepiped about $e$ with face normals $e_1,\ldots,e_{4n}$ and $e_1+e_{4n+s}$, $1\le s\le3$. Each boundary point admits an exterior ball tangent to a noncharacteristic supporting face, and dilation preserves this property. On each $D_j$, choose $w=M-|x|^2>0$. The self-adjoint operator $f\mapsto w\Delta_b(wf)$ has zeroth-order coefficient $w\Delta_b w=-8nw<0$, which supplies the strictly negative zeroth-order term in Bony's construction for Theorem~\ref{t:sub-dirichlet}.

Fix a pole $\eta$ and let $\Gamma_\eta$ be the fundamental solution
from Theorem~\ref{t:sub-kernel}. For each $j$ with $\eta\in D_j$, let
$H_{j,\eta}$ denote the harmonic extension of $\Gamma_\eta|_{\partial D_j}$.
By the comparison principle and the Green kernel formula in
Theorem~\ref{t:sub-dirichlet},
\[
 G_j(\xi,\eta)=\Gamma_\eta(\xi)-H_{j,\eta}(\xi),\qquad
 0\le G_j\le G_{j+1},\qquad
 0\le H_{j,\eta}\le\sup_{\partial D_j}\Gamma_\eta\longrightarrow0.
\]
Extending each kernel by zero, we obtain monotone convergence to
$\Gamma_\eta(\xi)$ off the diagonal.

Let $v_j$ solve $-\Delta_b v_j=u^p$ in $D_j$ with zero boundary
values. By Theorem~\ref{t:sub-dirichlet}, comparison with $u$,
and monotone convergence, we have for every $\xi$
\[
 0\le v_j(\xi)=\int_{D_j}G_j(\xi,\eta)u(\eta)^p\,d\eta
 \ \uparrow\ v(\xi)=\int_{\QH}\Gamma_\eta(\xi)u(\eta)^p\,d\eta
 \le u(\xi).
\]

It remains to exclude a nonzero harmonic remainder. Set $b=u-v$ and
$m_0=\inf_{\QH} b$. Given $\xi,y$, choose a ball whose concentric
half-ball contains both points. For all sufficiently large $j$ and
every $\varepsilon>0$, the function $u-v_j-m_0+\varepsilon$ is
positive and harmonic on the larger ball. Applying
Theorem~\ref{t:sub-harnack} and letting first $j\to\infty$ and then
$\varepsilon\downarrow0$, we obtain
\[
 b(\xi)-m_0\le C\bigl(b(y)-m_0\bigr).
\]
The constant is independent of the ball, so taking the infimum over $y$ gives $b\equiv m_0$. If $m_0>0$, then $u\ge m_0$ and homogeneity gives
\[
 v(e)\ge m_0^p\int_{B_{2R}\setminus B_R}\Gamma(\eta^{-1})\,d\eta
       =c\,m_0^p R^2 \qquad (R>0),
\]
where the factor $R^2$ follows from Theorem~\ref{t:sub-kernel}.
Letting $R\to\infty$ contradicts $v(e)\le u(e)$. Thus $m_0=0$ and $u=v$.

Conversely, assume \eqref{e:riesz}. For $\phi\in C_c^\infty(\QH)$, Fubini's theorem and the distributional identity in Theorem~\ref{t:sub-kernel} give
\[
 \int_{\QH}u(-\Delta_b\phi)
 =\int_{\QH}u(\eta)^p
    \left(\int_{\QH}\Gamma_\eta(\xi)(-\Delta_b\phi(\xi))\,d\xi\right)d\eta
 =\int_{\QH}u^p\phi .
\]
Tonelli's theorem and \eqref{e:riesz} justify the interchange of
integrals, since the integral of the absolute value is
$\int_{\QH}u|\Delta_b\phi|<\infty$. Smoothness of $u$ gives the
equation pointwise.

\end{proof}

\begin{mprop}\label{p:morrey}
There is a constant $C$ depending only on $n$ such that for every smooth positive entire solution, every $a\in\QH$ and every $R>0$,
\begin{equation}\label{e:morrey}
 \int_{B_R(a)}u^p\le CR^{2n+2},\qquad
 \int_{\QH\setminus B_R(a)}d(a,\eta)^{2-Q}u(\eta)^p\,d\eta\le CR^{-2n-2}.
\end{equation}
\end{mprop}
\begin{proof}
Set $M_R=\int_{B_R(a)}u^p$. For $\xi\in B_R(a)$, restricting
\eqref{e:riesz} to $B_R(a)$ and using Theorem~\ref{t:sub-kernel}
gives $u(\xi)\ge cR^{2-Q}M_R$. Raising this inequality to the
$p$-th power and integrating over the ball yields
$M_R\ge cR^{-2}M_R^p$. Since $2/(p-1)=2n+2$, the first bound follows.
On the exterior dyadic annulus of inner radius $2^jR$, this bound
limits the contribution to the second integral to
$C(2^jR)^{-2n-2}$. Summing over $j\ge0$ proves the tail estimate.
\end{proof}

\subsection{Compactness and bubble reciprocity}
\begin{mprop}\label{p:compact}
Let $u_j$ be smooth positive entire solutions with $u_j(e)=1$ and
$u_j\le C_0$ on $B_{R_j}$, where $R_j\to\infty$. After passage to a
subsequence, $u_j\to u$ in $C^\infty_{\mathrm{loc}}$, with $u(e)=1$
and $u\le C_0$.
\end{mprop}
\begin{proof}
Fix concentric balls $B_R\Subset B_{2R}\Subset B_{3R}$ and choose
$\chi\in C_c^\infty(B_{3R})$ equal to one on $B_{2R}$. For large $j$,
the sources $\chi u_j^p$ are uniformly bounded in $L^2\cap L^{2Q/3}$.
The first estimate in Theorem~\ref{t:sub-potential} therefore bounds
$(\chi u_j^p)*\Gamma$ uniformly in $C_b^{0,1/2}$. The remainder
$u_j-(\chi u_j^p)*\Gamma$ is harmonic and uniformly bounded on $B_{2R}$.
Adding a fixed constant to make the remainders positive, we can apply
Theorem~\ref{t:sub-harnack} to bound their horizontal derivatives on $B_R$.
This gives a uniform local $1/2$-H\"older bound for $u_j$.

We also need a lower bound away from zero. Since $u_j(e)=1$, there
is a fixed $\delta>0$ such that $u_j\ge1/2$ on $B_\delta$ for all
large $j$. For $\xi\in B_R$ and $\eta\in B_\delta$,
Theorem~\ref{t:sub-kernel} gives
$\Gamma_\eta(\xi)\ge c_n(R+\delta)^{2-Q}$. Restricting \eqref{e:riesz}
to $B_\delta$ now gives the required lower bound on $B_R$, uniformly in $j$.

All derivatives of $t\mapsto t^p$ are bounded on compact subintervals
of $(0,\infty)$. A uniform local $C_b^{k,1/2}$ bound for $u_j$ thus
yields the same bound for $u_j^p$ and uniform $L^2$ bounds for the
horizontal derivatives of $\chi u_j^p$ through order $k$. The second
estimate in Theorem~\ref{t:sub-potential} gives two additional horizontal
derivatives of the potential, while Theorem~\ref{t:sub-harnack} controls
the derivatives of the harmonic remainder on a smaller ball. Iteration
on nested balls gives bounds of every order. The bracket relations
\eqref{eq:brackets} transfer these bounds to Euclidean derivatives.
The Arzel\`a--Ascoli theorem and a diagonal argument give the desired
convergence. The equation and the local bounds pass to the limit,
so the limit also satisfies \eqref{e:riesz} and \eqref{e:morrey}.
\end{proof}

\begin{mprop}\label{p:reciprocity}
For any smooth positive entire solution $u$ and $U\in\mathcal B$,
\begin{equation}\label{e:reciprocity}
 \begin{aligned}
 \int_{\QH}U^pu&=\int_{\QH}Uu^p<\infty,\\
 (p-1)\int_{\QH}(U^{p+1}-U^pu)&=\int_{\QH}U^{p+1}R_p(u/U-1),
 \end{aligned}
\end{equation}
where $R_p(t)=(1+t)^p-1-pt$ for $t\ge-1$. The last integral equals zero if and only if $u=U$.
\end{mprop}
\begin{proof}
Since $U$ decays like $\rho^{2-Q}$ at infinity, it is bounded by a
constant multiple of the fundamental solution in
Theorem~\ref{t:sub-kernel} with any fixed pole. Hence $\int Uu^p$ is
finite by \eqref{e:riesz}. Applying \eqref{e:riesz} to both $u$ and $U$,
we obtain the first identity by Tonelli's theorem and the symmetry of
the kernel. Formula~\eqref{e:finalbubble} and volume growth give the
integrability of $U^{p+1}$. Expanding $R_p$ and using the first identity
gives the second. Strict convexity and continuity characterize equality.
\end{proof}

\section{The divergence identity and cutoff estimates}\label{sec:identity}

We derive the identity announced in the introduction and use it to
estimate the integral of the defect over a ball in terms of integrals
over a surrounding annulus. The algebraic starting point is the
orthogonal decomposition of the symmetrized horizontal Hessian.
\subsection{Quaternionic projections}
For a horizontal matrix $M$, define
\[
 P_3M=\tfrac14\left(M+\sum_{s=1}^3 J_s^{\mathsf T}MJ_s\right),
 \qquad P_-M=M-P_3M .
\]
\begin{mlmm}\label{lem:projection}
Every symmetric horizontal matrix $M$ satisfies
\[
 M=\tfrac{\operatorname{tr}M}{4n}I+P_3\mathring M+P_-M,\qquad
 |M|^2=\tfrac{(\operatorname{tr}M)^2}{4n}+|P_3\mathring M|^2+|P_-M|^2.
\]
\end{mlmm}
\begin{proof}
Each conjugation by $J_s$ is an orthogonal involution for the
Frobenius inner product. The product of two distinct conjugations is
the third, since $J_sJ_t=\pm J_l$ and the sign cancels. Thus each
conjugation permutes the four summands in $P_3M$. Their average is
fixed by all three conjugations, and any matrix fixed by all three
equals its average. It follows that $P_3$ is the orthogonal projection
onto the matrices commuting with every $J_s$, with complementary
projection $P_-$. Since conjugation fixes $I$ and preserves the trace,
the scalar part belongs to the range of $P_3$ and has squared norm
$(\operatorname{tr}M)^2/(4n)$.
\end{proof}

We next compute the divergences of the Hessian and its projections.
The order of the horizontal derivatives matters in these formulas.
\begin{mlmm}\label{lem:hessian}
For every smooth real-valued function $u$, the horizontal Hessian satisfies
\begin{equation}\label{eq:sb-H-div-table}
\begin{aligned}
\operatorname{div}(\nabla_b^2 u)&=\nabla_b\Delta_b u-4\sum_s J_s\nabla_b Z_su,\\
\operatorname{div}((\nabla_b^2 u)^{\mathsf T})&=\nabla_b\Delta_b u-2\sum_s J_s\nabla_b Z_su,\\
\operatorname{div}((\nabla_b^2 u)^{\mathrm{sym}})&=\nabla_b\Delta_b u-3\sum_s J_s\nabla_b Z_su,\\
\operatorname{div}((\nabla_b^2 u)^{\mathrm{skew}})&=-\sum_s J_s\nabla_b Z_su .
\end{aligned}
\end{equation}
The projected symmetric matrices satisfy
\begin{equation}\label{eq:sb-projected-div}
\begin{aligned}
\operatorname{div}(P_3((\nabla_b^2 u)^{\mathrm{sym}}))&=\tfrac14\nabla_b\Delta_b u+(n-1)\sum_s J_s\nabla_b Z_su,\\
\operatorname{div}(P_-((\nabla_b^2 u)^{\mathrm{sym}}))&=\tfrac34\nabla_b\Delta_b u-(n+2)\sum_s J_s\nabla_b Z_su,\\
\operatorname{div}\bigl(\overset{\circ}{P_3((\nabla_b^2 u)^{\mathrm{sym}})}\bigr)
  &=(n-1)\left(\tfrac1{4n}\nabla_b\Delta_b u+\sum_s J_s\nabla_b Z_su\right).
\end{aligned}
\end{equation}
\end{mlmm}
\begin{proof}
Since $[X_\alpha,X_\beta]=2\sum_s(J_s)_{\alpha\beta}Z_s$
and each $Z_s$ commutes with $X_\alpha$,
\[
\begin{aligned}
X_\alpha X_\beta X_\alpha u
 &=X_\beta\Delta_b u+
   2\sum_s(J_s)_{\alpha\beta}X_\alpha Z_su,\\
X_\alpha X_\alpha X_\beta u
 &=X_\alpha X_\beta X_\alpha u+
   2\sum_s(J_s)_{\alpha\beta}X_\alpha Z_su .
\end{aligned}
\]
By skew-symmetry, each sum multiplying \(2\) equals
$-\bigl(\sum_s J_s\nabla_b Z_su\bigr)_\beta$.
Taking the half-sum and half-difference of the two divergences gives
the formulas for the symmetric and skew parts in \eqref{eq:sb-H-div-table}.

For fixed \(s\), antisymmetry in \(\alpha,i\) gives
\[
 (J_s)_{i\alpha}X_\alpha X_i
 =\tfrac12(J_s)_{i\alpha}[X_\alpha,X_i]=-4n Z_s ,
\]
where \(i\) is also summed over the horizontal coordinates. Applying this
operator to \(X_j u\) and multiplying by \((J_s)_{j\beta}\), with \(j\)
summed, yields
\[
 \operatorname{div}(J_s^{\mathsf T}(\nabla_b^2 u)J_s)=4nJ_s\nabla_b Z_su.
\]
The bracket gives $(\nabla_b^2 u)^{\mathrm{skew}}=\sum_j(Z_j u)J_j$, with \(j=1,2,3\) in this sum.
Conjugation by \(J_s\) fixes \(J_s\) and negates the other two units, so
\[
\begin{aligned}
 J_s^{\mathsf T}(\nabla_b^2 u)^{\mathrm{skew}} J_s&=2(Z_su)J_s-(\nabla_b^2 u)^{\mathrm{skew}},\\
 \operatorname{div}(J_s^{\mathsf T} (\nabla_b^2 u)^{\mathrm{sym}} J_s)
 &=(4n+2)J_s\nabla_b Z_su-\sum_j J_j\nabla_b Z_ju .
\end{aligned}
\]
Our convention for matrix divergence gives
\(\operatorname{div}((Z_su)J_s)=-J_s\nabla_b Z_su\).
Summing the last divergence over \(s\) yields
\((4n-1)\sum_s J_s\nabla_b Z_su\). Adding
\(\operatorname{div}((\nabla_b^2 u)^{\mathrm{sym}})\) and dividing
by four gives the \(P_3\) formula in \eqref{eq:sb-projected-div}.
The \(P_-\) formula follows by subtraction from
\(\operatorname{div}((\nabla_b^2 u)^{\mathrm{sym}})\).
Finally, \(P_3\) preserves the trace, so passing to the trace-free
part subtracts \(\nabla_b\Delta_b u/(4n)\).
\end{proof}

\begin{mlmm}\label{lem:gradient}
For every smooth real function $u$,
\begin{align*}
 \operatorname{div} (\nabla_b u\otimes\nabla_b u)
 &= (\Delta_b u)\nabla_b u+(\nabla_b^2 u)^{\mathsf T}\nabla_b u,\\
 \operatorname{div} P_3 (\nabla_b u\otimes\nabla_b u)
 &= \tfrac14(\Delta_b u)\nabla_b u
   +\bigl(\tfrac12 (\nabla_b^2 u)^{\mathrm{sym}}-P_3((\nabla_b^2 u)^{\mathrm{sym}})\bigr)\nabla_b u
   +\tfrac{4n-2}{4}(\nabla_b^2 u)^{\mathrm{skew}} \nabla_b u,\\
 \operatorname{div} P_- (\nabla_b u\otimes\nabla_b u)
 &= \tfrac34(\Delta_b u)\nabla_b u
   +\bigl(\tfrac12 (\nabla_b^2 u)^{\mathrm{sym}}+P_3((\nabla_b^2 u)^{\mathrm{sym}})\bigr)\nabla_b u
   -\tfrac{4n+2}{4}(\nabla_b^2 u)^{\mathrm{skew}} \nabla_b u .
\end{align*}
\end{mlmm}
\begin{proof}
The $\beta$-component of the first divergence is
$(\Delta_b u)X_\beta u+\sum_\alpha(X_\alpha u)X_\alpha X_\beta u$. For each \(s\),
\(\operatorname{div}(J_s \nabla_b u)=(J_s)_{\alpha\beta}X_\alpha X_\beta u=4nZ_su\)
by antisymmetry and the bracket. Thus
\[
 \operatorname{div}\bigl(J_s \nabla_b u\otimes J_s \nabla_b u\bigr)
 =4n(Z_su)J_s \nabla_b u+J_s(\nabla_b^2 u)^{\mathsf T}J_s \nabla_b u.
\]
The definition of $P_3$ and the signs $-,+,+$ of $J_sJ_jJ_s$ for fixed $j$ give
\[
\begin{aligned}
 \sum_s J_s(\nabla_b^2 u)^{\mathrm{sym}}J_s
   &=(\nabla_b^2 u)^{\mathrm{sym}}-4P_3((\nabla_b^2 u)^{\mathrm{sym}}),\\
 \sum_s J_s(\nabla_b^2 u)^{\mathrm{skew}}J_s
   &=(\nabla_b^2 u)^{\mathrm{skew}} .
\end{aligned}
\]
In the fourfold average defining \(P_3 (\nabla_b u\otimes\nabla_b u)\),
the two symmetric contributions therefore total
\((2(\nabla_b^2 u)^{\mathrm{sym}}-4P_3((\nabla_b^2 u)^{\mathrm{sym}}))\nabla_b u\), and the skew contributions total
\((-1+4n-1)(\nabla_b^2 u)^{\mathrm{skew}} \nabla_b u\).
This proves the second identity. Subtracting it from the first gives
the third, with coefficient of the skew part equal to
\(-1-(4n-2)/4=-(4n+2)/4\).
\end{proof}

\subsection{A sum of squares}
The divergence identity depends on a real parameter $\lambda$.
We retain this parameter throughout the calculation and take
$\lambda=8$ in the proof of Proposition~\ref{p:annuli}.
For entire solutions, Theorem~\ref{t:rigidity} identifies the
solutions with $\mathsf D=\mathsf E=0$ as the standard bubbles.
\begin{mthm}\label{thm:sos}
Let $u$ be a smooth positive solution of \eqref{e:pde} on an open subset
of $\QH$. Define the symmetric trace-free tensors
\[
\begin{aligned}
 \mathsf D&=P_-\!\left(\overset{\circ}{(\nabla_b^2 u)^{\mathrm{sym}}}
          -\frac{p}{u}\overset{\circ}{(\nabla_b u\otimes\nabla_b u)}\right),\\
 \mathsf E&=P_3\!\left(\overset{\circ}{(\nabla_b^2 u)^{\mathrm{sym}}}
          +\frac{p-2}{u}\overset{\circ}{(\nabla_b u\otimes\nabla_b u)}\right),
 \qquad \mathsf T=\mathsf D+\mathsf E.
\end{aligned}
\]
Contracting $\mathsf D$ with the horizontal gradient, we set
\[
 \mathsf d_s=\tfrac12(\mathsf D-J_s\mathsf D J_s)\nabla_b u,\qquad
 \mathsf d=\mathsf D\nabla_b u=\sum_s\mathsf d_s .
\]
For each central index $s$, set
\begin{equation}\label{sem:u-a}
\begin{aligned}
 \mathsf a_s={}&\sum_{t\ne s}\bigg[
 \frac{(n+1)u}{2}J_t\nabla_b Z_tu
 -\frac14J_t(\nabla_b^2 u)^{\mathsf T}J_t\nabla_b u\\
 &\hspace{29mm}-\frac{n+1}{2}(Z_tu)J_t\nabla_b u\bigg]
 +\frac{|\nabla_b u|^2}{4(n+1)u}\nabla_b u,\qquad
 \mathsf a=\sum_s\mathsf a_s .
\end{aligned}
\end{equation}
Define the deviations from the mean and the third-order tensor $\mathsf C$ by
\[
 \delta\mathsf d_s=\mathsf d_s-\tfrac13\mathsf d,\qquad
 \delta\mathsf a_s=\mathsf a_s-\tfrac13\mathsf a,
\]
\begin{equation}\label{sem:u-C}
\begin{aligned}
 \mathsf C_{\alpha\beta\gamma}
 ={}&(X_\alpha u)\mathsf T_{\beta\gamma}+(X_\beta u)\mathsf T_{\alpha\gamma}\\
 &+\sum_s\big[(J_s\nabla_b u)_\alpha(J_s\mathsf T)_{\beta\gamma}
             +(J_s\nabla_b u)_\beta(J_s\mathsf T)_{\alpha\gamma}\big].
\end{aligned}
\end{equation}
For $\lambda\in\mathbb R$ define
\begin{equation}\label{sem:u-flux}
\begin{aligned}
 \mathcal J_\lambda
 ={}&\left(1+\frac{n|\nabla_b u|^2}{(n+1)u^{p+1}}\right)\mathsf T\nabla_b u\\
 &+4nu^{-p}\sum_s (Z_su)\left[J_s\mathsf E\nabla_b u+\mathsf D J_s\nabla_b u
       +\lambda J_s\mathsf a_s-\left(2+\frac{\lambda}{3}\right)J_s\mathsf a\right],
\end{aligned}
\end{equation}
\begin{equation}\label{sem:u-Q}
\begin{aligned}
 \mathsf Q_\lambda
 ={}&\tfrac12\left|\mathsf d-\mathsf E\nabla_b u+\tfrac43\mathsf a\right|^2
      +2\left|\mathsf E\nabla_b u-\tfrac23\mathsf a\right|^2+\tfrac29|\mathsf a|^2\\
 &+3\sum_s\left|\delta\mathsf d_s+\tfrac{\lambda+4}{6}\delta\mathsf a_s\right|^2
      +\left(4-\tfrac{(\lambda-8)^2}{12}\right)\sum_s|\delta\mathsf a_s|^2.
\end{aligned}
\end{equation}
Then at every point we have
\begin{equation}\label{sem:u-SOS}
 {\operatorname{div}\mathcal J_\lambda
 =|\mathsf D|^2+|\mathsf E|^2
 +\frac{n\,u^{-p-1}}{8(n+1)}|\mathsf C|^2
 +\frac{4n\,u^{-p-1}}{n+1}\mathsf Q_\lambda.}
\end{equation}
The coefficients of all the squares are nonnegative for
$8-4\sqrt3\le\lambda\le8+4\sqrt3$.
\end{mthm}

We first compute the divergences of $\mathsf D$ and $\mathsf E$.
The two gradient corrections in their definitions arise naturally
by differentiating a conformal factor and its reciprocal. We then
compute the rotated divergences and the norm of $\mathsf C$ before
combining the terms in the divergence of the flux.

\begin{mlmm}\label{lem:corrected-hess-div}
For every smooth positive solution \(u\) of \eqref{e:pde},
\begin{equation}\label{eq:corrected-hess-div}
\begin{aligned}
 \operatorname{div} \mathsf D&=-\frac{p}{u}(\mathsf D \nabla_b u+\mathsf a),\\
 \operatorname{div} \mathsf E&=\frac{(2-n)\mathsf E \nabla_b u+(n-1)\mathsf a}{(n+1)u}.
\end{aligned}
\end{equation}
\end{mlmm}
\begin{proof}
Introduce the conformal factor $h$ by
\begin{equation}\label{eq:changeOfVariables}
 h=\frac{u^{p-1}}{8n(n+1)},\qquad
 \nabla_b h=\frac{(p-1)h}{u}\nabla_b u .
\end{equation}
Since \(p-1=1/(n+1)\), the chain
rule for the symmetrized Hessian of a composition gives
\[
\begin{aligned}
 (\nabla_b^2 h)^{\mathrm{sym}}&=\frac{(p-1)h}{u}
       \left((\nabla_b^2 u)^{\mathrm{sym}}+\frac{p-2}{u}(\nabla_b u\otimes\nabla_b u)\right),\\
 (\nabla_b^2(h^{-1}))^{\mathrm{sym}}&=-\frac{p-1}{hu}
       \left((\nabla_b^2 u)^{\mathrm{sym}}-\frac{p}{u}(\nabla_b u\otimes\nabla_b u)\right).
\end{aligned}
\]
Both \(P_-\) and the trace-free part of \(P_3\) annihilate scalar
matrices. Hence the definitions of \(\mathsf D\) and \(\mathsf E\) give
\begin{equation}\label{eq:corrected-hess-chain}
 -hP_-((\nabla_b^2(h^{-1}))^{\mathrm{sym}})=\frac{p-1}{u}\mathsf D,\qquad
 \frac1h\overset{\circ}{P_3((\nabla_b^2 h)^{\mathrm{sym}})}=\frac{p-1}{u}\mathsf E .
\end{equation}
Taking the trace in the first Hessian formula and substituting
\(\Delta_b u=-u^p\), \(u^{p-1}=8n(n+1)h\), and
\(\nabla_b h=(p-1)h \nabla_b u/u\) yields
\[
 \Delta_b h=-8nh^2-\frac{n}{h}|\nabla_b h|^2,\qquad
 \Delta_b(h^{-1})=-h^{-2}\Delta_b h+2h^{-3}|\nabla_b h|^2
                  =8n+(n+2)h^{-3}|\nabla_b h|^2 .
\]
Here \((p-2)/(p-1)=-n\).

We now express \(\mathsf a\) in terms of derivatives of \(h\).
When we sum \eqref{sem:u-a} over the central index, each inner summand
occurs twice. Using \(1/(p-1)=n+1\), we obtain
\begin{align*}
 \frac{(p-1)^2}{u^2}\mathsf a
 &=\frac{p-1}{u}\sum_s J_s\nabla_b Z_su
   -\frac{(p-1)^2}{2u^2}\sum_s J_s(\nabla_b^2 u)^{\mathsf T}J_s \nabla_b u\\
 &\quad-\frac{p-1}{u^2}(\nabla_b^2 u)^{\mathrm{skew}} \nabla_b u
   +\frac{3(p-1)^3}{4u^3}|\nabla_b u|^2 \nabla_b u .
\end{align*}
We claim that the same vector can be written as
\begin{equation}\label{eq:mixed-total-h}
 \frac{(p-1)^2}{u^2}\mathsf a
 =\frac1h \sum_s J_s\nabla_b Z_sh
  +\frac1{h^2}\left(2P_3((\nabla_b^2 h)^{\mathrm{sym}})-\tfrac12 \nabla_b^2 h\right)\nabla_b h
  +\frac{3}{4h^3}|\nabla_b h|^2 \nabla_b h .
\end{equation}
Indeed, applying the two conjugation formulas from
Lemma~\ref{lem:gradient} to \(h\) gives
\[
 2P_3((\nabla_b^2 h)^{\mathrm{sym}})-\tfrac12 \nabla_b^2 h
 =-\tfrac12\sum_sJ_s(\nabla_b^2 h)^{\mathsf T}J_s-(\nabla_b^2 h)^{\mathrm{skew}} .
\]
In the first term of \eqref{eq:mixed-total-h}, differentiation of
\(Z_sh=(p-1)hZ_su/u\) gives
\[
 \frac1h \sum_s J_s\nabla_b Z_sh=\frac{p-1}{u}\sum_s J_s\nabla_b Z_su+
        \frac{(p-1)(p-2)}{u^2}(\nabla_b^2 u)^{\mathrm{skew}} \nabla_b u .
\]
For each \(s\), the rank-one term in \(\nabla_b^2 h\) annihilates \(J_s \nabla_b u\), since
\(\langle \nabla_b u,J_s \nabla_b u\rangle=0\). Hence
\[
\begin{aligned}
 h^{-2}J_s(\nabla_b^2 h)^{\mathsf T}J_s\nabla_b h
   &=(p-1)^2u^{-2}J_s(\nabla_b^2 u)^{\mathsf T}J_s\nabla_b u,\\
 h^{-2}(\nabla_b^2 h)^{\mathrm{skew}}\nabla_b h
   &=(p-1)^2u^{-2}(\nabla_b^2 u)^{\mathrm{skew}}\nabla_b u.
\end{aligned}
\]
The combined skew coefficient is
\((p-1)(p-2)-(p-1)^2=-(p-1)\). The cubic term follows from
\(\nabla_b h/h=(p-1)\nabla_b u/u\). This proves \eqref{eq:mixed-total-h}.

Apply the last line of \eqref{eq:sb-projected-div} to \(h\).
The product rule, including the derivative of \(h^{-1}\), yields
\begin{align*}
 &\operatorname{div}\left(h^{-1}\overset{\circ}{P_3((\nabla_b^2 h)^{\mathrm{sym}})}\right)
       +\frac{2n-1}{h^2}\overset{\circ}{P_3((\nabla_b^2 h)^{\mathrm{sym}})}\nabla_b h\\
 &\qquad=(n-1)\left[
       \frac2{h^2}\overset{\circ}{P_3((\nabla_b^2 h)^{\mathrm{sym}})}\nabla_b h
       +\frac1{4nh}\nabla_b\Delta_b h+\frac1h \sum_s J_s\nabla_b Z_sh\right].
\end{align*}
Removing the trace adds \(-(\Delta_b h)\nabla_b h/(2nh^2)\) to the expression
with \(2P_3((\nabla_b^2 h)^{\mathrm{sym}})\nabla_b h/h^2\). The scalar equation and
\(\nabla_b|\nabla_b h|^2=2(\nabla_b^2 h)\nabla_b h\) give
\[
 -\frac{\Delta_b h}{2nh^2}\nabla_b h+\frac{\nabla_b\Delta_b h}{4nh}
 =\left(4+\frac{|\nabla_b h|^2}{2h^3}\right)\nabla_b h
   -4\nabla_b h-\frac{(\nabla_b^2 h)\nabla_b h}{2h^2}+\frac{|\nabla_b h|^2}{4h^3}\nabla_b h .
\]
Thus the bracket equals \((p-1)^2 \mathsf a/u^2\) by \eqref{eq:mixed-total-h}.

For \(h^{-1}\), we combine the \(P_-\) formula in
\eqref{eq:sb-projected-div} with the scalar equation for \(h^{-1}\) to obtain
\begin{align*}
 &\operatorname{div}\left(-hP_-((\nabla_b^2(h^{-1}))^{\mathrm{sym}})\right)-(2n+3)P_-((\nabla_b^2(h^{-1}))^{\mathrm{sym}})\nabla_b h\\
 &\qquad=-(n+2)\left[2P_-((\nabla_b^2(h^{-1}))^{\mathrm{sym}})\nabla_b h
           +\frac{3h}{4}\nabla_b(h^{-3}|\nabla_b h|^2)
           -h\sum_s J_s\nabla_b Z_s(h^{-1})\right].
\end{align*}
Expanding the three terms in brackets gives
\begin{align*}
 2P_-((\nabla_b^2(h^{-1}))^{\mathrm{sym}})\nabla_b h
  &=-\frac2{h^2}P_-((\nabla_b^2 h)^{\mathrm{sym}})\nabla_b h+\frac3{h^3}|\nabla_b h|^2 \nabla_b h,\\
 \frac{3h}{4}\nabla_b(h^{-3}|\nabla_b h|^2)
  &=\frac3{2h^2}(\nabla_b^2 h)\nabla_b h-\frac9{4h^3}|\nabla_b h|^2 \nabla_b h,\\
 -h\sum_sJ_s\nabla_b Z_s(h^{-1})
  &=\frac1h \sum_s J_s\nabla_b Z_sh-\frac2{h^2}(\nabla_b^2 h)^{\mathrm{skew}} \nabla_b h .
\end{align*}
Indeed, \((\nabla_b^2(h^{-1}))^{\mathrm{sym}}=-h^{-2}(\nabla_b^2 h)^{\mathrm{sym}}+2h^{-3}(\nabla_b h\otimes\nabla_b h)\), and
\(P_3 (\nabla_b h\otimes\nabla_b h)\) is the average of \((\nabla_b h\otimes\nabla_b h)\) and its three rotations.
Only \((\nabla_b h\otimes\nabla_b h)\) contributes when this average acts on \(\nabla_b h\), giving
\(P_-(\nabla_b h\otimes\nabla_b h)\nabla_b h=\tfrac34|\nabla_b h|^2 \nabla_b h\).
The last line uses \(Z_s(h^{-1})=-h^{-2}Z_sh\).
Adding the three lines yields \eqref{eq:mixed-total-h}, because
\[
 -2P_-((\nabla_b^2 h)^{\mathrm{sym}})+\tfrac32 \nabla_b^2 h-2(\nabla_b^2 h)^{\mathrm{skew}}
   =2P_3((\nabla_b^2 h)^{\mathrm{sym}})-\tfrac12 \nabla_b^2 h,\qquad 3-\tfrac94=\tfrac34 .
\]

In both matrix divergences insert \eqref{eq:corrected-hess-chain} and
\(\nabla_b h/h=(p-1)\nabla_b u/u\). Multiplication by \(u/(p-1)\) then gives
\begin{align*}
 \operatorname{div} \mathsf D
 &=\frac{1-(2n+3)(p-1)}{u}\mathsf D \nabla_b u
        -\frac{(n+2)(p-1)}{u}\mathsf a,\\
 \operatorname{div} \mathsf E
 &=\frac{1-(2n-1)(p-1)}{u}\mathsf E \nabla_b u
        +\frac{(n-1)(p-1)}{u}\mathsf a .
\end{align*}
The two leading numerators simplify to \(-(n+2)/(n+1)=-p\)
and \((2-n)/(n+1)\), respectively. This proves \eqref{eq:corrected-hess-div}.
The calculation also covers \(n=1\), since it never requires division by \(n-1\).
\end{proof}

To differentiate the flux we use the following product rule, valid for
any smooth symmetric horizontal matrix field $M$, smooth positive
function $u$, and real number $\lambda$,
\begin{equation}\label{eq:weighted-current}
\begin{aligned}
 u^{-\lambda}\operatorname{div}(u^\lambda M\nabla_b u)
 ={}&M:(\nabla_b^2 u)^{\mathrm{sym}}
    +\langle\operatorname{div}M,\nabla_b u\rangle\\
 &+\frac{\lambda}{u}\langle M\nabla_b u,\nabla_b u\rangle .
\end{aligned}
\end{equation}
Indeed, $X_\alpha$ differentiates the three factors
$u^\lambda$, $M_{\alpha\beta}$ and $X_\beta u$ in turn.
Symmetry of $M$ removes the skew Hessian from the last contraction.

\begin{mlmm}\label{lem:sos-divergences}
Let \(u\) be a smooth positive solution of \eqref{e:pde}.
For every \(s\),
\begin{equation}\label{eq:sos-contractions}
\begin{aligned}
 \sum_j\mathsf d_j&=\mathsf D \nabla_b u,&
 J_s \mathsf D J_s \nabla_b u&=\mathsf D \nabla_b u-2\mathsf d_s,\\
 \langle J_s \nabla_b u,\mathsf E \nabla_b u\rangle&=0,& (\nabla_b^2 u)^{\mathrm{skew}}&=\sum_j(Z_j u)J_j .
\end{aligned}
\end{equation}
The ordinary and rotated divergences satisfy
\begin{equation}\label{eq:sos-divergences}
\begin{aligned}
 \operatorname{div}(\mathsf D \nabla_b u)&=|\mathsf D|^2-\tfrac p u\langle \nabla_b u,\mathsf a\rangle,\\
 \operatorname{div}(\mathsf E \nabla_b u)&=|\mathsf E|^2+
       \frac{2\langle \nabla_b u,\mathsf E \nabla_b u\rangle+(n-1)\langle \nabla_b u,\mathsf a\rangle}{(n+1)u},\\
 \operatorname{div}(J_s \mathsf E \nabla_b u)&=\frac{n-1}{(n+1)u}\langle J_s \nabla_b u,\mathsf a\rangle,\\
 \operatorname{div}(\mathsf D J_s \nabla_b u)&=-\tfrac p u\langle J_s \nabla_b u,\mathsf a\rangle,\\
 \operatorname{div}(J_s\mathsf a_s)&=-\frac{\langle J_s\nabla_b u,\mathsf a\rangle}{(n+1)u},\\
 \operatorname{div}(J_s\mathsf a)&=-\frac{3\langle J_s\nabla_b u,\mathsf a\rangle}{(n+1)u}.
\end{aligned}
\end{equation}
Moreover,
\begin{equation}\label{eq:sos-weight-gradient}
\begin{aligned}
 &\nabla_b\left(1+\frac{n|\nabla_b u|^2}{(n+1)u^{p+1}}\right)\\
 &\qquad=\frac{2n}{n+1}u^{-p-1}
 \left[\mathsf D \nabla_b u+\mathsf E \nabla_b u+(\nabla_b^2 u)^{\mathrm{skew}} \nabla_b u
       -\left(\frac{u^p}{4n}+\frac{|\nabla_b u|^2}{4(n+1)u}\right)\nabla_b u\right].
\end{aligned}
\end{equation}
\end{mlmm}
\begin{proof}
Each quaternionic conjugation permutes the four terms in the average
\(P_3\). Thus \(\mathsf E\) commutes with every \(J_s\), while \(P_3 \mathsf D=0\)
gives \(\sum_sJ_s \mathsf D J_s=\mathsf D\). In particular \(J_s \mathsf E\) is
skew-symmetric, so \(\langle J_s \nabla_b u,\mathsf E \nabla_b u\rangle=0\).
The first two formulas in \eqref{eq:sos-contractions} follow by summing
and rearranging \(2\mathsf d_s=(\mathsf D-J_s \mathsf D J_s)\nabla_b u\), respectively.
The last formula is the bracket relation.

By definition, the symmetric Hessian has the two orthogonal components
\[
\begin{aligned}
 P_-((\nabla_b^2 u)^{\mathrm{sym}})&=\mathsf D+\tfrac p u P_- (\nabla_b u\otimes\nabla_b u),\\
 \overset{\circ}{P_3((\nabla_b^2 u)^{\mathrm{sym}})}
   &=\mathsf E-\tfrac{p-2}{u}\overset{\circ}{P_3 (\nabla_b u\otimes\nabla_b u)}.
\end{aligned}
\]
Since \(\mathsf D,\mathsf E\) are symmetric and trace-free in the corresponding
projection ranges, their contractions with \(\nabla_b^2 u\) are
\[
 \mathsf D:(\nabla_b^2 u)=|\mathsf D|^2+\tfrac p u\langle \nabla_b u,\mathsf D \nabla_b u\rangle,\qquad
 \mathsf E:(\nabla_b^2 u)=|\mathsf E|^2-\tfrac{p-2}{u}\langle \nabla_b u,\mathsf E \nabla_b u\rangle .
\]
Indeed, both tensors are orthogonal to the skew and scalar parts of
the Hessian. Since the projections are self-adjoint, we can pair each
tensor directly with \(\nabla_b u\otimes\nabla_b u\).
Substitute \eqref{eq:corrected-hess-div} into the product rule
\(\operatorname{div}(M \nabla_b u)=\langle\operatorname{div} M,\nabla_b u\rangle+M:(\nabla_b^2 u)\).
For \(\mathsf D\), the terms involving
\(\langle \nabla_b u,\mathsf D \nabla_b u\rangle\) cancel.
For \(\mathsf E\), after factoring out \(1/u\), the corresponding
coefficient is \((2-n)/(n+1)-(p-2)=2/(n+1)\).
This proves the first two identities in \eqref{eq:sos-divergences}.

The rotated product rule is
\[
 \operatorname{div}(M J_s \nabla_b u)
 =\langle\operatorname{div} M,J_s \nabla_b u\rangle+(M J_s):(\nabla_b^2 u).
\]
For \(M=\mathsf E\), the matrix \(\mathsf E J_s\) is skew-symmetric and
\((\mathsf E J_s):J_j=\mathsf E:(J_j J_s^{\mathsf T})=0\),
since the last matrix is \(I\) for \(j=s\) and skew-symmetric for \(j\ne s\).
Hence \((\mathsf E J_s):(\nabla_b^2 u)=0\) by \eqref{eq:sos-contractions}.
Using \(\mathsf E J_s=J_s \mathsf E\) and \(\langle J_s \nabla_b u,\mathsf E \nabla_b u\rangle=0\)
in the rotated product rule gives the third divergence.

For \(M=\mathsf D\), the same trace and symmetry argument gives
\((\mathsf D J_s):J_j=0\) for all \(j\). If \(M\) is symmetric and commutes
with \(J_s\), then \(M J_s^{\mathsf T}\) is skew-symmetric, so
\((\mathsf D J_s):M=\mathsf D:(M J_s^{\mathsf T})=0\).
This applies to both \(P_3((\nabla_b^2 u)^{\mathrm{sym}})\) and
\(P_3 (\nabla_b u\otimes\nabla_b u)\).
Also, \((\mathsf D J_s):\mathsf D=0\) because \(\operatorname{tr}(J_s^{\mathsf T}\mathsf D^2)=0\).
Expanding \((\nabla_b^2 u)^{\mathrm{sym}}=P_3((\nabla_b^2 u)^{\mathrm{sym}})+\mathsf D+(p/u)P_- (\nabla_b u\otimes\nabla_b u)\) leaves precisely
\[
 (\mathsf D J_s):(\nabla_b^2 u)=\tfrac p u (\mathsf D J_s):(\nabla_b u\otimes\nabla_b u)
             =\tfrac p u\langle \mathsf D \nabla_b u,J_s \nabla_b u\rangle .
\]
This cancels the \(\mathsf D \nabla_b u\) term of \(\langle\operatorname{div} \mathsf D,J_s \nabla_b u\rangle\),
giving the fourth divergence.

Fix a cyclic permutation $(s,t,l)$ of $(1,2,3)$. Since
$J_j^{\mathsf T}=-J_j$, the bracket relation gives, for every smooth $f$,
\[
 \operatorname{div}(J_j\nabla_b f)
 =\tfrac12\sum_{\alpha,\beta}(J_j)_{\alpha\beta}[X_\alpha,X_\beta]f
 =4n Z_jf.
\]
Multiplication of \eqref{sem:u-a} by $J_s$ gives
\[
\begin{aligned}
 J_s\mathsf a_s
 &=\tfrac{(n+1)u}{2}
       (J_l\nabla_b Z_tu-J_t\nabla_b Z_lu)\\
 &\quad-\tfrac14\bigl(
     J_l(\nabla_b^2 u)^{\mathsf T}J_t\nabla_b u
    -J_t(\nabla_b^2 u)^{\mathsf T}J_l\nabla_b u\bigr)\\
 &\quad-\tfrac{n+1}{2}
       \bigl((Z_tu)J_l\nabla_b u-(Z_lu)J_t\nabla_b u\bigr)
       +\tfrac{|\nabla_b u|^2}{4(n+1)u}J_s\nabla_b u .
\end{aligned}
\]
Identify each horizontal vector with the vector field having the same
coefficients in the frame $(X_\alpha)$. The difference in the second
line is the horizontal part of $[J_t\nabla_b u,J_l\nabla_b u]$.
Indeed, differentiating the coefficients of $J_l\nabla_b u$ along
$J_t\nabla_b u$ gives $J_l(\nabla_b^2 u)^{\mathsf T}J_t\nabla_b u$,
and interchanging the two fields
gives the second term. The coefficient of $Z_j$ in the bracket is
$2\langle J_t\nabla_b u,J_jJ_l\nabla_b u\rangle$, which equals
$-2|\nabla_b u|^2$ for $j=s$ and zero for $j=t,l$.
Haar divergence satisfies
$\operatorname{div}[V,W]=V(\operatorname{div}W)-W(\operatorname{div}V)$,
as follows by expanding the bracket in Cartesian coordinates and canceling
the two traces of products of first derivatives. Since the frame fields
have zero Haar divergence, we obtain
\[
\begin{aligned}
 &\operatorname{div}\bigl(J_l(\nabla_b^2 u)^{\mathsf T}J_t\nabla_b u
                     -J_t(\nabla_b^2 u)^{\mathsf T}J_l\nabla_b u\bigr)\\
 &=2Z_s(|\nabla_b u|^2)
 +4n\bigl(\langle J_t\nabla_b u,\nabla_b Z_lu\rangle
          -\langle J_l\nabla_b u,\nabla_b Z_tu\rangle\bigr).
\end{aligned}
\]
The divergence of $J_l\nabla_b Z_tu-J_t\nabla_b Z_lu$ vanishes because
$Z_lZ_tu=Z_tZ_lu$. Differentiation of its prefactor contributes
$(n+1)/2$ times the parenthesized difference of inner products above.
Differentiation of $(Z_tu)J_l\nabla_b u-(Z_lu)J_t\nabla_b u$ gives the
negative of that difference, since the two terms $4n(Z_tu)(Z_lu)$ cancel.
The total coefficient is $(n+1)/2-n+(n+1)/2=1$. Thus
\[
\begin{aligned}
 \operatorname{div}(J_s\mathsf a_s)
 &=\langle J_t\nabla_b u,\nabla_b Z_lu\rangle
     -\langle J_l\nabla_b u,\nabla_b Z_tu\rangle-\tfrac12 Z_s(|\nabla_b u|^2)
   +\operatorname{div}\left(\tfrac{|\nabla_b u|^2}{4(n+1)u}J_s\nabla_b u\right)\\
 &=-\sum_j\langle J_s\nabla_b u,J_j\nabla_b Z_ju\rangle
   +\frac{\langle J_s\nabla_b u,\nabla_b|\nabla_b u|^2\rangle
                +4n|\nabla_b u|^2 Z_su}{4(n+1)u}.
\end{aligned}
\]
Indeed, the $j=s$ inner product in the sum is
$\langle\nabla_b u,\nabla_b Z_su\rangle=\tfrac12 Z_s(|\nabla_b u|^2)$
by central commutation, while $J_t^{\mathsf T}J_s=J_l$ and
$J_l^{\mathsf T}J_s=-J_t$ give the other two. In the divergence of the
last term, differentiating $u^{-1}$ contributes zero by skew-symmetry.

To compute $\langle J_s\nabla_b u,\mathsf a\rangle$, observe that
each inner summand in \eqref{sem:u-a} occurs twice in $\mathsf a$.
Transposing the matrices in the $j=s,t,l$ terms, respectively, gives
\[
\begin{aligned}
 &\sum_j\langle J_s\nabla_b u,J_j(\nabla_b^2 u)^{\mathsf T}J_j\nabla_b u\rangle\\
 &=\langle J_s\nabla_b u,(\nabla_b^2 u)\nabla_b u\rangle
   +\langle J_t\nabla_b u,
      [\nabla_b^2 u-(\nabla_b^2 u)^{\mathsf T}]J_l\nabla_b u\rangle\\
 &=\tfrac12\langle J_s\nabla_b u,\nabla_b|\nabla_b u|^2\rangle
     -2|\nabla_b u|^2 Z_su .
\end{aligned}
\]
Here $(\nabla_b^2 u)\nabla_b u=\tfrac12\nabla_b|\nabla_b u|^2$ by the
product rule, and $(\nabla_b^2 u)^{\mathrm{skew}}=\sum_j(Z_ju)J_j$
by the bracket relation. The remaining contraction uses
$\langle J_s\nabla_b u,J_j\nabla_b u\rangle=\delta_{sj}|\nabla_b u|^2$.
Consequently
\[
\begin{aligned}
 \langle J_s\nabla_b u,\mathsf a\rangle
 &=(n+1)u\sum_j\langle J_s\nabla_b u,J_j\nabla_b Z_ju\rangle
   -\tfrac14\langle J_s\nabla_b u,\nabla_b|\nabla_b u|^2\rangle\\
 &\qquad+\bigl(1-(n+1)\bigr)|\nabla_b u|^2Z_su
 =-(n+1)u\operatorname{div}(J_s\mathsf a_s).
\end{aligned}
\]

For the remaining rotated divergence, consider $\mathsf a-2\mathsf a_s$
in \eqref{sem:u-a}. Of the inner summands, only the one indexed by $s$
survives, and it occurs twice. Thus
\[
\begin{aligned}
 J_s(\mathsf a-2\mathsf a_s)
 &=-(n+1)u\nabla_b Z_su
     +\tfrac12(\nabla_b^2 u)^{\mathsf T}J_s\nabla_b u
     +(n+1)(Z_su)\nabla_b u
     +\tfrac{|\nabla_b u|^2}{4(n+1)u}J_s\nabla_b u .
\end{aligned}
\]
In the divergence of $(\nabla_b^2 u)^{\mathsf T}J_s\nabla_b u$, the
derivative of the transposed Hessian is given componentwise by
\[
 \sum_\alpha X_\alpha X_\beta X_\alpha u
 =X_\beta\Delta_b u+\sum_\alpha[X_\alpha,X_\beta]X_\alpha u
 =X_\beta\Delta_b u-2\sum_j(J_j\nabla_b Z_ju)_\beta.
\]
The contribution from differentiating $J_s\nabla_b u$ is
\[
\begin{aligned}
 \sum_{\alpha,\beta,\gamma}
   (X_\beta X_\alpha u)(J_s)_{\beta\gamma}(X_\alpha X_\gamma u)
 &=\langle J_s,(\nabla_b^2 u)^2\rangle_{\mathrm F}\\
 &=-\operatorname{tr}\left((\nabla_b^2 u)^{\mathrm{sym}}
   [(\nabla_b^2 u)^{\mathrm{skew}}J_s+
          J_s(\nabla_b^2 u)^{\mathrm{skew}}]\right)
 =2(Z_su)\Delta_b u.
\end{aligned}
\]
The squares of the symmetric and skew parts are both symmetric, so
their Frobenius products with the skew matrix vanish. Cyclicity of the
trace gives the middle expression from the two cross terms, and
$J_jJ_s+J_sJ_j=-2\delta_{js}I$ gives the last equality.
The two terms containing $\langle\nabla_b u,\nabla_b Z_su\rangle$
in $\operatorname{div}(J_s(\mathsf a-2\mathsf a_s))$ cancel. The terms
involving the equation that remain are
\[
\begin{aligned}
 &-(n+1)u\Delta_b Z_su+(n+2)(Z_su)\Delta_b u
       +\tfrac12\langle J_s\nabla_b u,\nabla_b\Delta_b u\rangle\\
 &=\bigl((n+1)p-(n+2)\bigr)u^pZ_su=0,
\end{aligned}
\]
since $\Delta_b Z_su=Z_s\Delta_b u=-pu^{p-1}Z_su$,
$\nabla_b\Delta_b u=-pu^{p-1}\nabla_b u$ and $p=(n+2)/(n+1)$.
We therefore obtain
\[
\begin{aligned}
 \operatorname{div}(J_s(\mathsf a-2\mathsf a_s))
 &=-\sum_j\langle J_s\nabla_b u,J_j\nabla_b Z_ju\rangle
    +\operatorname{div}\left(\tfrac{|\nabla_b u|^2}{4(n+1)u}J_s\nabla_b u\right)
 =\operatorname{div}(J_s\mathsf a_s).
\end{aligned}
\]
In particular $\operatorname{div}(J_s\mathsf a)
=3\operatorname{div}(J_s\mathsf a_s)
=-3\langle J_s\nabla_b u,\mathsf a\rangle/((n+1)u)$.

Finally, orthogonality of \(\nabla_b u\) to each \(J_s \nabla_b u\) gives
\[
 P_- (\nabla_b u\otimes\nabla_b u)\,\nabla_b u=\tfrac34|\nabla_b u|^2 \nabla_b u,\qquad
 \overset{\circ}{P_3 (\nabla_b u\otimes\nabla_b u)}\,\nabla_b u
    =\left(\tfrac14-\tfrac1{4n}\right)|\nabla_b u|^2 \nabla_b u .
\]
Restoring the scalar Hessian trace \(-u^p/(4n)\), the two symmetric
components above now give
\[
 (\nabla_b^2 u)^{\mathrm{sym}} \nabla_b u=\mathsf D \nabla_b u+\mathsf E \nabla_b u-\frac{u^p}{4n}\nabla_b u
   +\left(\frac{3p}{4}-(p-2)\frac{n-1}{4n}\right)
        \frac{|\nabla_b u|^2}{u}\nabla_b u .
\]
The gradient on the left of \eqref{eq:sos-weight-gradient} equals
\[
 \frac{2n}{n+1}u^{-p-1}
 \left[(\nabla_b^2 u)\nabla_b u-\frac{p+1}{2u}|\nabla_b u|^2 \nabla_b u\right].
\]
Using \(\nabla_b^2 u=(\nabla_b^2 u)^{\mathrm{sym}}+(\nabla_b^2 u)^{\mathrm{skew}}\), the net cubic coefficient in the bracket is
\[
 \frac{3(n+2)+(n-1)}{4(n+1)}
       -\frac{2(2n+3)}{4(n+1)}=-\frac{1}{4(n+1)} .
\]
This gives \eqref{eq:sos-weight-gradient} at every point.
\end{proof}

\begin{mlmm}\label{lem:sos-central}
For every smooth positive solution $u$ of \eqref{e:pde} and every central index $s$,
\begin{equation}\label{eq:sos-central}
\begin{aligned}
 &-(n+1)uJ_s\nabla_b Z_su+(n+2)(Z_su)J_s\nabla_b u
      -(\nabla_b^2 u)^{\mathrm{skew}}\nabla_b u\\
 &\quad=\tfrac12\left[\mathsf E\nabla_b u-\mathsf d-2\mathsf a
       +2\mathsf d_s+4\mathsf a_s-(\nabla_b^2 u)^{\mathrm{skew}}\nabla_b u\right.\\
 &\hspace{40mm}\left.
       -\left(\frac{u^p}{4n}+\frac{|\nabla_b u|^2}{4(n+1)u}\right)\nabla_b u\right].
\end{aligned}
\end{equation}
\end{mlmm}

\begin{proof}
In \eqref{sem:u-a}, subtracting $2\mathsf a_s$ from $\mathsf a$
leaves twice the $s$-th inner summand and one copy of the final term,
\[
\begin{aligned}
 \mathsf a-2\mathsf a_s
 &=(n+1)uJ_s\nabla_b Z_su-\tfrac12J_s(\nabla_b^2 u)^{\mathsf T}J_s\nabla_b u\\
 &\qquad-(n+1)(Z_su)J_s\nabla_b u
             +\tfrac{|\nabla_b u|^2}{4(n+1)u}\nabla_b u .
\end{aligned}
\]
Also $2\mathsf d_s-\mathsf d=-J_s\mathsf D J_s\nabla_b u$ by definition.
We compute the two Hessian terms together. Since $P_-I=0$,
\[
 (\nabla_b^2 u)^{\mathsf T}-\mathsf D
 =P_3((\nabla_b^2 u)^{\mathrm{sym}})
   +\tfrac pu P_-(\nabla_b u\otimes\nabla_b u)
   -(\nabla_b^2 u)^{\mathrm{skew}} .
\]
If $M$ lies in the range of $P_3$, then $J_s M J_s=-M$ because
$M$ commutes with $J_s$ and $J_s^2=-I$. Moreover,
\[
\begin{aligned}
 P_3(\nabla_b u\otimes\nabla_b u)\nabla_b u
 &=\tfrac14\left(\nabla_b u|\nabla_b u|^2
      +\sum_j J_j\nabla_b u\langle J_j\nabla_b u,\nabla_b u\rangle\right)
 =\tfrac14|\nabla_b u|^2\nabla_b u,\\
 J_sP_-(\nabla_b u\otimes\nabla_b u)J_s\nabla_b u
 &=J_s\nabla_b u\langle\nabla_b u,J_s\nabla_b u\rangle
   +P_3(\nabla_b u\otimes\nabla_b u)\nabla_b u
 =\tfrac14|\nabla_b u|^2\nabla_b u .
\end{aligned}
\]
For the skew part, we use $J_sJ_jJ_s=-J_s$ for $j=s$ and
$J_sJ_jJ_s=J_j$ otherwise. Thus
\[
 -J_s(\nabla_b^2 u)^{\mathrm{skew}}J_s
 =2(Z_su)J_s-(\nabla_b^2 u)^{\mathrm{skew}} .
\]
Expanding $\mathsf E$ cancels $P_3((\nabla_b^2 u)^{\mathrm{sym}})$
against its conjugate from the transposed Hessian. The preceding
calculations then give
\[
\begin{aligned}
 &\bigl(\mathsf E+J_s[(\nabla_b^2 u)^{\mathsf T}-\mathsf D]J_s\bigr)\nabla_b u\\
 &=\left[\tfrac{u^p}{4n}
     +\left((p-2)\bigl(\tfrac14-\tfrac1{4n}\bigr)+\tfrac p4\right)
                       \tfrac{|\nabla_b u|^2}{u}\right]\nabla_b u
       +\bigl(2(Z_su)J_s-(\nabla_b^2 u)^{\mathrm{skew}}\bigr)\nabla_b u .
\end{aligned}
\]
Here the scalar coefficient of $|\nabla_b u|^2/u$ is
$[-(n-1)+(n+2)]/[4(n+1)]=3/[4(n+1)]$.
Insert this expression and the formula for $\mathsf a-2\mathsf a_s$
into twice the right-hand side of \eqref{eq:sos-central}.
The terms in $u^p/(4n)$ multiplying $\nabla_b u$ cancel, and the
coefficient of $|\nabla_b u|^2/[4(n+1)u]$ is $3-2-1=0$.
What remains is
\[
 -2(n+1)uJ_s\nabla_b Z_su
 +[2(n+1)+2](Z_su)J_s\nabla_b u
 -2(\nabla_b^2 u)^{\mathrm{skew}}\nabla_b u ,
\]
twice the left-hand side. This holds for all three values of $s$.
\end{proof}

\begin{mlmm}\label{lem:sos-norm}
For every smooth positive solution $u$ of \eqref{e:pde}, the tensor in \eqref{sem:u-C} satisfies
\begin{equation}\label{eq:sos-norm}
\begin{aligned}
 |\mathsf C|^2={}&8|\nabla_b u|^2(|\mathsf D|^2+|\mathsf E|^2)\\
 &+16\left[|\mathsf d|^2-|\mathsf E\nabla_b u|^2
     +2\langle\mathsf d,\mathsf E\nabla_b u\rangle-2\sum_s|\mathsf d_s|^2\right].
\end{aligned}
\end{equation}
\end{mlmm}

\begin{proof}[Proof of Lemma~\ref{lem:sos-norm}]
In the sums below, $U$ and $V$ range independently over $I,J_1,J_2,J_3$.
In \eqref{sem:u-C} the two sums obtained by exchanging $\alpha$ and
$\beta$ have the same squared norm. Each squared norm is
\[
 \sum_{U,V}
 \langle U\nabla_b u,V\nabla_b u\rangle
 \langle U\mathsf T,V\mathsf T\rangle_{\mathrm F}
 =4|\nabla_b u|^2|\mathsf T|^2,
\]
since $U^{\mathsf T}V$ is skew-symmetric for $U\ne V$ and each
$U$ is orthogonal. In their cross term, summing first over
$\alpha,\beta$ gives
\begin{align*}
 &\sum_{\alpha,\beta,\gamma}
 (U\nabla_b u)_\alpha(U\mathsf T)_{\beta\gamma}
 (V\nabla_b u)_\beta(V\mathsf T)_{\alpha\gamma}\\
 &\qquad=
 \langle\mathsf T U^{\mathsf T}V\nabla_b u,
        \mathsf T V^{\mathsf T}U\nabla_b u\rangle,
\end{align*}
where $\mathsf T$ is symmetric. The four diagonal pairs each give
$|\mathsf T\nabla_b u|^2$. For $U\ne V$ the two matrices
$U^{\mathsf T}V$ and $V^{\mathsf T}U$ are negatives of
one another. For each $s=1,2,3$, both orders of $\{I,J_s\}$ and both
orders of its complementary pair give $U^{\mathsf T}V=\pm J_s$.
Including the factor two from the cross term therefore gives
\[
 |\mathsf C|^2=8|\nabla_b u|^2|\mathsf T|^2
 +8\left(|\mathsf T\nabla_b u|^2
           -\sum_s|\mathsf T J_s\nabla_b u|^2\right).
\]
The images of $P_-$ and $P_3$ are orthogonal, so
$|\mathsf T|^2=|\mathsf D|^2+|\mathsf E|^2$.
Since $P_3\mathsf D=0$, we have
$\sum_sJ_s\mathsf D J_s=\mathsf D$ and hence
$\sum_s\mathsf d_s=\mathsf d$. Also $J_s\mathsf E=\mathsf E J_s$,
and the definition of $\mathsf d_s$ gives
$\mathsf D J_s\nabla_b u=J_s(2\mathsf d_s-\mathsf d)$.
Consequently
\begin{align*}
 \sum_s|\mathsf T J_s\nabla_b u|^2
 &=4\sum_s|\mathsf d_s|^2
 +4\langle\mathsf d,\mathsf E\nabla_b u-\mathsf d\rangle
 +3|\mathsf E\nabla_b u-\mathsf d|^2\\
 &=4\sum_s|\mathsf d_s|^2+3|\mathsf E\nabla_b u|^2
   -|\mathsf d|^2-2\langle\mathsf d,\mathsf E\nabla_b u\rangle .
\end{align*}
Subtracting this expression from
$|\mathsf T\nabla_b u|^2=|\mathsf d+\mathsf E\nabla_b u|^2$
gives \eqref{eq:sos-norm}.
\end{proof}

\begin{proof}[Proof of Theorem~\ref{thm:sos}]
We apply the product rule separately to the two lines of
\eqref{sem:u-flux}. Since $(n+1)p=n+2$, adding the first two
divergences in \eqref{eq:sos-divergences} gives
\[
 \operatorname{div}(\mathsf T\nabla_b u)
 =|\mathsf D|^2+|\mathsf E|^2+
 \frac{\langle\nabla_b u,2\mathsf E\nabla_b u-3\mathsf a\rangle}
      {(n+1)u}.
\]
Multiply the divergence of the first line of \eqref{sem:u-flux}
by $(n+1)u^{p+1}/(4n)$. After subtracting
\[
 \frac{(n+1)u^{p+1}+n|\nabla_b u|^2}{4n}
       (|\mathsf D|^2+|\mathsf E|^2)
\]
we obtain, by \eqref{eq:sos-weight-gradient},
\begin{align*}
 &\frac12|\mathsf d+\mathsf E\nabla_b u|^2
 +\frac12\langle(\nabla_b^2 u)^{\mathrm{skew}}\nabla_b u,
                         \mathsf d+\mathsf E\nabla_b u\rangle\\
 &\quad+\frac12\left(\frac{u^p}{4n}
            +\frac{|\nabla_b u|^2}{4(n+1)u}\right)
      \langle\nabla_b u,-\mathsf d+3\mathsf E\nabla_b u-6\mathsf a\rangle .
\end{align*}
Indeed, the scalar multiplying
$\langle\nabla_b u,2\mathsf E\nabla_b u-3\mathsf a\rangle$
is $u^p/(4n)+|\nabla_b u|^2/(4(n+1)u)$. Differentiating the weight
subtracts half this scalar times
$\langle\nabla_b u,\mathsf d+\mathsf E\nabla_b u\rangle$.

For the second line of \eqref{sem:u-flux}, the vector multiplying
$4nu^{-p}Z_su$ is, by \eqref{eq:sos-contractions},
\[
 J_s\bigl(\mathsf E\nabla_b u-\mathsf d+2\mathsf d_s
                    -2\mathsf a+\lambda\delta\mathsf a_s\bigr).
\]
By the last four identities in \eqref{eq:sos-divergences}, its
divergence is $3\langle J_s\nabla_b u,\mathsf a\rangle/((n+1)u)$,
since $(n-1)-(n+2)-\lambda+3(2+\lambda/3)=3$.
After multiplication by $(n+1)u^{p+1}/(4n)$, these divergences
contribute $3\langle(\nabla_b^2 u)^{\mathrm{skew}}\nabla_b u,\mathsf a\rangle$,
using $(\nabla_b^2 u)^{\mathrm{skew}}=\sum_s(Z_su)J_s$.
Differentiating $u^{-p}Z_su$ and moving $J_s$ to the first slot
contributes
\begin{align*}
 \sum_s\big\langle
 &-(n+1)u J_s\nabla_b Z_su+(n+2)(Z_su)J_s\nabla_b u,\\[-2pt]
 &\mathsf E\nabla_b u-\mathsf d+2\mathsf d_s
                      -2\mathsf a+\lambda\delta\mathsf a_s\big\rangle .
\end{align*}
By \eqref{eq:sos-central} the first slot equals
\begin{align*}
 &\frac12\big(\mathsf E\nabla_b u-\mathsf d-2\mathsf a
              +2\mathsf d_s+4\mathsf a_s\big)
 +\frac12(\nabla_b^2 u)^{\mathrm{skew}}\nabla_b u\\
 &\hspace{20mm}-\frac12
 \left(\frac{u^p}{4n}+\frac{|\nabla_b u|^2}{4(n+1)u}\right)\nabla_b u .
\end{align*}
The second slots sum to
$3\mathsf E\nabla_b u-\mathsf d-6\mathsf a$, since
$\sum_s\mathsf d_s=\mathsf d$ and $\sum_s\delta\mathsf a_s=0$.
Thus the terms containing the displayed scalar cancel those from the
first line of the flux. The vector paired with
$(\nabla_b^2 u)^{\mathrm{skew}}\nabla_b u$ becomes
\[
 \tfrac12(\mathsf d+\mathsf E\nabla_b u)+3\mathsf a+
 \tfrac12(3\mathsf E\nabla_b u-\mathsf d-6\mathsf a)
 =2\mathsf E\nabla_b u .
\]
This pairing vanishes by
$\langle J_s\nabla_b u,\mathsf E\nabla_b u\rangle=0$.

To evaluate the remaining sum, write
$\mathsf d_s=\mathsf d/3+\delta\mathsf d_s$ and
$\mathsf a_s=\mathsf a/3+\delta\mathsf a_s$ in both factors.
The cross terms between the means and the deviations sum to zero.
With the same multiplier as before, we obtain
\begin{align*}
 \frac{(n+1)u^{p+1}}{4n}\operatorname{div}\mathcal J_\lambda
 ={}&\frac{(n+1)u^{p+1}+n|\nabla_b u|^2}{4n}
                     (|\mathsf D|^2+|\mathsf E|^2)\\
 &+\tfrac12|\mathsf d+\mathsf E\nabla_b u|^2\\
 &+\tfrac32\langle\mathsf E\nabla_b u-\tfrac13\mathsf d-\tfrac23\mathsf a,
                  \mathsf E\nabla_b u-\tfrac13\mathsf d-2\mathsf a\rangle\\
 &+\tfrac12\sum_s\langle2\delta\mathsf d_s+4\delta\mathsf a_s,
                         2\delta\mathsf d_s+\lambda\delta\mathsf a_s\rangle .
\end{align*}
By \eqref{eq:sos-norm}, we can separate out $|\mathsf C|^2/32$. Its first term
is $|\nabla_b u|^2(|\mathsf D|^2+|\mathsf E|^2)/4$.
Subtracting its remaining terms contributes
\[
 -\tfrac16|\mathsf d|^2+\tfrac12|\mathsf E\nabla_b u|^2
 -\langle\mathsf d,\mathsf E\nabla_b u\rangle
 +\sum_s|\delta\mathsf d_s|^2,
\]
where $\sum_s|\mathsf d_s|^2=|\mathsf d|^2/3+\sum_s|\delta\mathsf d_s|^2$.
In the second and third lines of the divergence formula the
coefficients of $|\mathsf d|^2$, $|\mathsf E\nabla_b u|^2$ and
$\langle\mathsf d,\mathsf E\nabla_b u\rangle$ are respectively
$1/2+1/6$, $1/2+3/2$ and $1-1$. The terms involving $\mathsf a$
in those lines give
$2|\mathsf a|^2+(4/3)\langle\mathsf d,\mathsf a\rangle
 -4\langle\mathsf E\nabla_b u,\mathsf a\rangle$.
The terms involving the means now combine to give
\begin{align*}
 &\tfrac12|\mathsf d|^2+\tfrac52|\mathsf E\nabla_b u|^2
 -\langle\mathsf d,\mathsf E\nabla_b u\rangle
 +\tfrac43\langle\mathsf d,\mathsf a\rangle
 -4\langle\mathsf E\nabla_b u,\mathsf a\rangle+2|\mathsf a|^2\\
 &\quad=\tfrac12|\mathsf d-\mathsf E\nabla_b u+\tfrac43\mathsf a|^2
 +2|\mathsf E\nabla_b u|^2-\tfrac83\langle\mathsf E\nabla_b u,\mathsf a\rangle
 +\tfrac{10}{9}|\mathsf a|^2\\
 &\quad=\tfrac12|\mathsf d-\mathsf E\nabla_b u+\tfrac43\mathsf a|^2
 +2|\mathsf E\nabla_b u-\tfrac23\mathsf a|^2+\tfrac29|\mathsf a|^2.
\end{align*}
Combining the last line of the divergence formula with the remaining
deviation term from $|\mathsf C|^2/32$ gives
\begin{align*}
 &3\sum_s|\delta\mathsf d_s|^2
 +(\lambda+4)\sum_s\langle\delta\mathsf d_s,\delta\mathsf a_s\rangle
 +2\lambda\sum_s|\delta\mathsf a_s|^2\\
 &\quad=3\sum_s\left|\delta\mathsf d_s+
                  \tfrac{\lambda+4}{6}\delta\mathsf a_s\right|^2
 +\left(2\lambda-\tfrac{(\lambda+4)^2}{12}\right)
        \sum_s|\delta\mathsf a_s|^2 .
\end{align*}
The last coefficient is
$(24\lambda-(\lambda+4)^2)/12=4-(\lambda-8)^2/12$.
Together, these two completions of squares give \eqref{sem:u-Q}.
Multiplying by $4nu^{-p-1}/(n+1)$ recovers \eqref{sem:u-SOS},
since the coefficient of $|\mathsf C|^2$ becomes
$nu^{-p-1}/(8(n+1))$. This proves the identity for every real
$\lambda$. The fixed square coefficients and prefactors are positive
for $u>0$ and $n\ge1$. The last coefficient is nonnegative exactly
when $(\lambda-8)^2\le48$, with equality at $8\pm4\sqrt3$.
The computation applies also where $\nabla_b u=0$.
\end{proof}
\subsection{The annular estimate}
From now on we take $\lambda=8$, so that every square in
\eqref{sem:u-Q} has a strictly positive coefficient. We use two
forms of the annular estimate. The first retains the integral of
the defect over the annulus, a feature needed at the endpoint.

\begin{mprop}\label{thm:annular}\label{p:annuli}
Let $a\in\QH$, $R>0$, and $\mathcal A_R(a)=B_{3R}(a)\setminus B_{R/2}(a)$. A smooth positive solution of \eqref{e:pde} on a neighborhood of $\overline{B_{3R}(a)}$ satisfies
\begin{equation}\label{eq:annular}
\begin{aligned}
\left(\int_{B_R(a)}\operatorname{div}\mathcal J_8\right)^2
&\le C\left(R^{-2}\int_{\mathcal A_R(a)}u^{p+1}
       +R^{-4}\int_{\mathcal A_R(a)}u^2
       +R^{-6}\int_{\mathcal A_R(a)}u^{3-p}\right)\\
&\hspace{2em}\cdot\int_{B_{2R}(a)\setminus B_R(a)}\operatorname{div}\mathcal J_8,\\
\int_{B_R(a)}\operatorname{div}\mathcal J_8
&\le C\left(R^{-2}\int_{\mathcal A_R(a)}u^{p+1}
       +R^{-4}\int_{\mathcal A_R(a)}u^2
       +R^{-6}\int_{\mathcal A_R(a)}u^{3-p}\right).
\end{aligned}
\end{equation}
Here $C$ depends only on $n$.
\end{mprop}

\begin{mlmm}\label{lem:cutoff-formulas}
For a smooth positive solution of \eqref{e:pde}, the horizontal derivatives satisfy
\begin{align}
\nabla_b|\nabla_b u|^2
 &=2(\mathsf d+\mathsf E\nabla_b u)+2\sum_s(Z_su)J_s\nabla_b u
 +2\left[\left(1+\frac1{4(n+1)}\right)\frac{|\nabla_b u|^2}{u}
             -\frac{u^p}{4n}\right]\nabla_b u,\label{eq:cutoff-gradient}\\
\langle\nabla_b Z_su,J_s\nabla_b u\rangle
 &=\frac{\left\langle2\mathsf a_s-\mathsf a+\mathsf d_s
                  +(\mathsf E\nabla_b u-\mathsf d)/2,\nabla_b u\right\rangle}{(n+1)u}
 -\frac{|\nabla_b u|^4}{8(n+1)^2u^2}
 -\frac{u^{p-1}|\nabla_b u|^2}{8n(n+1)}.\label{eq:cutoff-central-gradient}
\end{align}
The associated divergence identities are
\begin{align}
\operatorname{div}(u\nabla_b u)&=|\nabla_b u|^2-u^{p+1},\label{eq:cutoff-div-first}\\
\operatorname{div}(u^{-p}|\nabla_b u|^2\nabla_b u)
 &=\left(1-\frac1{2(n+1)}\right)\frac{|\nabla_b u|^4}{u^{p+1}}
   -\left(1+\frac{1}{2n}\right)|\nabla_b u|^2
 \notag\\
 &\quad+2u^{-p}\langle\mathsf d+\mathsf E\nabla_b u,\nabla_b u\rangle,
   \label{eq:cutoff-div-quartic}\\
\operatorname{div}(u^{2-p}\nabla_b u)
 &=(2-p)u^{1-p}|\nabla_b u|^2-u^2,\label{eq:cutoff-div-weighted}\\
\operatorname{div}\left(u^{1-p}\sum_s(Z_su)J_s\nabla_b u\right)
 &=4n u^{1-p}\sum_s|Z_su|^2
 -\frac{3|\nabla_b u|^4}{8(n+1)^2u^{p+1}}
 -\frac{3|\nabla_b u|^2}{8n(n+1)}\notag\\
 &\quad+\frac{u^{-p}}{2(n+1)}
       \langle3\mathsf E\nabla_b u-\mathsf d-2\mathsf a,\nabla_b u\rangle.
       \label{eq:cutoff-div-central}
\end{align}
At $\lambda=8$ the flux satisfies
\begin{equation}\label{eq:cutoff-coercivity}
\begin{gathered}
\operatorname{div}\mathcal J_8\ge0,\qquad
u^{-p-1}\bigl(|\mathsf d+\mathsf E\nabla_b u|^2
       +|3\mathsf E\nabla_b u-\mathsf d-2\mathsf a|^2\bigr)
       \le C\operatorname{div}\mathcal J_8,\\
|\mathcal J_8|^2\le C(\operatorname{div}\mathcal J_8)\left(|\nabla_b u|^2+\frac{|\nabla_b u|^4}{u^{p+1}}
       +u^{1-p}\sum_s|Z_su|^2\right).
\end{gathered}
\end{equation}

\end{mlmm}

\begin{proof}[Proof of Lemma~\ref{lem:cutoff-formulas}]
Multiplying \eqref{eq:sos-weight-gradient} by $(n+1)u^{p+1}/n$
and expanding the derivative gives
\[
\begin{aligned}
 \nabla_b|\nabla_b u|^2-(p+1)\frac{|\nabla_b u|^2}{u}\nabla_b u
 ={}&2(\mathsf d+\mathsf E\nabla_b u)+2\sum_s(Z_su)J_s\nabla_b u\\
 &-2\left(\frac{u^p}{4n}+\frac{|\nabla_b u|^2}{4(n+1)u}\right)\nabla_b u .
\end{aligned}
\]
Since $p=1+1/(n+1)$, collecting the terms parallel to $\nabla_b u$
gives \eqref{eq:cutoff-gradient}. Take the inner product of
\eqref{eq:sos-central} with $\nabla_b u$. Skew-symmetry gives
$\langle J_t\nabla_b u,\nabla_b u\rangle=0$ for every $t$, so
\[
\begin{aligned}
 (n+1)u\langle\nabla_b Z_su,J_s\nabla_b u\rangle
 ={}&\langle2\mathsf a_s-\mathsf a+\mathsf d_s
                         +(\mathsf E\nabla_b u-\mathsf d)/2,\nabla_b u\rangle\\
 &-\frac12\left(\frac{u^p}{4n}
                  +\frac{|\nabla_b u|^2}{4(n+1)u}\right)|\nabla_b u|^2 .
\end{aligned}
\]
Division by $(n+1)u$ gives \eqref{eq:cutoff-central-gradient}.

For any differentiable $F$ on $(0,\infty)$ the equation gives
$\operatorname{div}(F(u)\nabla_b u)=F'(u)|\nabla_b u|^2-F(u)u^p$.
Taking $F(u)=u$ and $F(u)=u^{2-p}$ proves
\eqref{eq:cutoff-div-first} and \eqref{eq:cutoff-div-weighted}.
For \eqref{eq:cutoff-div-quartic}, the product rule gives
\[
 \operatorname{div}(u^{-p}|\nabla_b u|^2\nabla_b u)
 =u^{-p}\langle\nabla_b|\nabla_b u|^2,\nabla_b u\rangle
  -p\,u^{-p-1}|\nabla_b u|^4-|\nabla_b u|^2 .
\]
Substitution of \eqref{eq:cutoff-gradient} leaves the contraction
$2u^{-p}\langle\mathsf d+\mathsf E\nabla_b u,\nabla_b u\rangle$.
The quartic coefficient is $2+1/[2(n+1)]-p=1-1/[2(n+1)]$,
and the quadratic coefficient is $-1-2/(4n)$.

By the bracket relation the skew part of $\nabla_b^2 u$ equals $\sum_t(Z_tu)J_t$.
Consequently
\[
 \operatorname{div}(J_s\nabla_b u)
 =\sum_{\alpha,\beta}(J_s)_{\alpha\beta}X_\alpha X_\beta u
 =\sum_t(Z_tu)\operatorname{tr}(J_s^{\mathsf T}J_t)=4n Z_su ,
\]
since $J_s^{\mathsf T}J_t$ is the identity for $s=t$ and is skew
otherwise. Differentiation of the weight $u^{1-p}$ contributes zero
by $\langle\nabla_b u,J_s\nabla_b u\rangle=0$. The remaining terms are
\[
 u^{1-p}\sum_s\bigl(\langle\nabla_b Z_su,J_s\nabla_b u\rangle
                              +4n|Z_su|^2\bigr).
\]
Inserting \eqref{eq:cutoff-central-gradient} gives three copies of
each scalar term. The summed vector is
$2\mathsf a-3\mathsf a+\mathsf d+
3(\mathsf E\nabla_b u-\mathsf d)/2=(3\mathsf E\nabla_b u-\mathsf d-2\mathsf a)/2$.
This proves \eqref{eq:cutoff-div-central}.

At $\lambda=8$ the five square coefficients in \eqref{sem:u-Q} are
$1/2,2,2/9,3,4$, so \eqref{sem:u-SOS} gives
$\operatorname{div}\mathcal J_8\ge0$.
The third square controls $|\mathsf a|^2$ by a constant multiple of
$\mathsf Q_8$. Applying the triangle inequality to the second and then
the first square gives the same control of $|\mathsf E\nabla_b u|^2$
and $|\mathsf d|^2$, respectively. The last two squares control
$\sum_s(|\delta\mathsf a_s|^2+|\delta\mathsf d_s|^2)$, since
$\delta\mathsf d_s=(\delta\mathsf d_s+2\delta\mathsf a_s)
 -2\delta\mathsf a_s$. Adding back the means and using
$J_s\mathsf D J_s\nabla_b u=\mathsf d-2\mathsf d_s$ yields
\[
 u^{-p-1}\left(|\mathsf d|^2+|\mathsf E\nabla_b u|^2+|\mathsf a|^2
          +\sum_s(|\mathsf a_s|^2+|\mathsf D J_s\nabla_b u|^2)\right)
 \le C(n)\operatorname{div}\mathcal J_8
\]
by the coefficient $4n/(n+1)$ in \eqref{sem:u-SOS}. This also
bounds the two squared combinations in \eqref{eq:cutoff-coercivity}.

For the unweighted part of \eqref{sem:u-flux}, Cauchy--Schwarz gives
\[
 |\mathsf T\nabla_b u|^2
 \le 2(|\mathsf D|^2+|\mathsf E|^2)|\nabla_b u|^2
 \le 2(\operatorname{div}\mathcal J_8)|\nabla_b u|^2 .
\]
For the weighted part, $\mathsf T\nabla_b u=\mathsf d+\mathsf E\nabla_b u$ gives
\[
 \left|\frac{n|\nabla_b u|^2}{(n+1)u^{p+1}}\mathsf T\nabla_b u\right|^2
 \le C(n)(\operatorname{div}\mathcal J_8)
               \frac{|\nabla_b u|^4}{u^{p+1}} .
\]
For the central part, Cauchy--Schwarz in $s$ and orthogonality of
each $J_s$ give
\[
\begin{aligned}
 &\left|4nu^{-p}\sum_s(Z_su)
   \left[J_s\mathsf E\nabla_b u+\mathsf D J_s\nabla_b u+8J_s\mathsf a_s
                        -\tfrac{14}{3}J_s\mathsf a\right]\right|^2\\
 &\quad\le C(n)u^{-2p}\sum_t|Z_tu|^2
       \sum_s\bigl(|\mathsf E\nabla_b u|^2+|\mathsf D J_s\nabla_b u|^2
                              +|\mathsf a_s|^2+|\mathsf a|^2\bigr)\\
 &\quad\le C(n)(\operatorname{div}\mathcal J_8)
                                  u^{1-p}\sum_t|Z_tu|^2 .
\end{aligned}
\]
The squared norm of the sum is at most three times the sum of the
three squared norms. This gives the last bound in
\eqref{eq:cutoff-coercivity}, including points where $\nabla_b u=0$.
\end{proof}

\begin{proof}[Proof of Proposition~\ref{thm:annular}]
All constants in this proof depend only on $n$. We first estimate the
derivatives of $u$ for an arbitrary smooth cutoff $0\le\chi\le1$
compactly supported in the domain of the solution. All integrals below
are finite because $u$ is smooth and positive on this support.
Testing \eqref{eq:cutoff-div-first} with $\chi^4$ and using
$4u|\nabla_b u|\chi^3|\nabla_b\chi|
\le\tfrac12|\nabla_b u|^2\chi^4+Cu^2\chi^2|\nabla_b\chi|^2$ yields
\begin{equation}\label{eq:cutoff-quadratic}
\int|\nabla_b u|^2\chi^4\le C\left(\int u^{p+1}\chi^4
                         +\int u^2\chi^2|\nabla_b\chi|^2\right).
\end{equation}
Next we test \eqref{eq:cutoff-div-quartic} with $\chi^4$ and apply
Young's inequality with exponents $4/3$ and $4$ to the product
\[
u^{-p}|\nabla_b u|^3\chi^3|\nabla_b\chi|
=\left(\frac{|\nabla_b u|^4}{u^{p+1}}\chi^4\right)^{3/4}
 \left(u^{3-p}|\nabla_b\chi|^4\right)^{1/4}.
\]
By \eqref{eq:cutoff-coercivity} and H\"older's inequality, the vector term is bounded by
\[
C\int(\operatorname{div}\mathcal J_8)^{1/2}u^{(1-p)/2}|\nabla_b u|\chi^4
\le C\left(\int(\operatorname{div}\mathcal J_8)\chi^6\right)^{1/2}
      \left(\int u^{1-p}|\nabla_b u|^2\chi^2\right)^{1/2}.
\]
Since $1-1/[2(n+1)]\ge3/4$, absorption of the quartic cutoff term gives
\begin{equation}\label{eq:cutoff-quartic}
\begin{split}
\int\frac{|\nabla_b u|^4}{u^{p+1}}\chi^4\le C\bigg[&\int|\nabla_b u|^2\chi^4
 +\int u^{3-p}|\nabla_b\chi|^4\\
 &+\left(\int(\operatorname{div}\mathcal J_8)\chi^6\right)^{1/2}
      \left(\int u^{1-p}|\nabla_b u|^2\chi^2\right)^{1/2}\bigg].
\end{split}
\end{equation}
When we test \eqref{eq:cutoff-div-central} with $\chi^4$, orthogonality gives
$|\sum_s(Z_su)J_s\nabla_b u|^2=|\nabla_b u|^2\sum_s|Z_su|^2$. Young's inequality
therefore bounds the cutoff term by
\[
2n\int u^{1-p}\sum_s|Z_su|^2\chi^4
       +C\int u^{1-p}|\nabla_b u|^2\chi^2|\nabla_b\chi|^2.
\]
For the last integral, H\"older's inequality followed by Young's inequality gives
\[
\begin{aligned}
\int u^{1-p}|\nabla_b u|^2\chi^2|\nabla_b\chi|^2
&\le\left(\int\frac{|\nabla_b u|^4}{u^{p+1}}\chi^4\right)^{1/2}
   \left(\int u^{3-p}|\nabla_b\chi|^4\right)^{1/2}\\
&\le C\left(\int\frac{|\nabla_b u|^4}{u^{p+1}}\chi^4
                 +\int u^{3-p}|\nabla_b\chi|^4\right).
\end{aligned}
\]
The vector term satisfies the same H\"older estimate as before.
Absorbing the displayed $2n$ term and substituting
\eqref{eq:cutoff-quadratic}--\eqref{eq:cutoff-quartic} thus yields
\begin{equation}\label{eq:cutoff-combined}
\begin{split}
\int\chi^4\left(|\nabla_b u|^2+\frac{|\nabla_b u|^4}{u^{p+1}}
       +u^{1-p}\sum_s|Z_su|^2\right)\le C\bigg[&\int u^{p+1}\chi^4
 +\int u^2\chi^2|\nabla_b\chi|^2+\int u^{3-p}|\nabla_b\chi|^4\\
 &+\left(\int(\operatorname{div}\mathcal J_8)\chi^6\right)^{1/2}
      \left(\int u^{1-p}|\nabla_b u|^2\chi^2\right)^{1/2}\bigg].
\end{split}
\end{equation}
We test \eqref{eq:cutoff-div-weighted} with $\chi^2$ and use
\[
2u^{2-p}|\nabla_b u|\chi|\nabla_b\chi|
\le\frac{2-p}{2}u^{1-p}|\nabla_b u|^2\chi^2+Cu^{3-p}|\nabla_b\chi|^2,
\]
to obtain, since $2-p\ge1/2$,
\begin{equation}\label{eq:cutoff-weighted}
\int u^{1-p}|\nabla_b u|^2\chi^2
\le C\left(\int u^2\chi^2+\int u^{3-p}|\nabla_b\chi|^2\right).
\end{equation}
Integration by parts and \eqref{eq:cutoff-coercivity} also give
\[
\begin{aligned}
&\int(\operatorname{div}\mathcal J_8)\chi^6
=-6\int\chi^5\langle\mathcal J_8,\nabla_b\chi\rangle\\
&\quad\le C\|\nabla_b\chi\|_\infty\left(\int(\operatorname{div}\mathcal J_8)\chi^6\right)^{1/2}
\left(\int\chi^4\left(|\nabla_b u|^2+\frac{|\nabla_b u|^4}{u^{p+1}}
       +u^{1-p}\sum_s|Z_su|^2\right)\right)^{1/2}.
\end{aligned}
\]
If the integral on the left is positive, we divide by its square
root and square the result. Including the trivial case in which the integral vanishes,
we obtain
\begin{equation}\label{eq:cutoff-defect}
\int(\operatorname{div}\mathcal J_8)\chi^6\le C\|\nabla_b\chi\|_\infty^2\int\chi^4\left(|\nabla_b u|^2+\frac{|\nabla_b u|^4}{u^{p+1}}
       +u^{1-p}\sum_s|Z_su|^2\right).
\end{equation}
Substitute \eqref{eq:cutoff-defect} in \eqref{eq:cutoff-combined} and
use Young's inequality on the product of the two square roots. One half
of the left-hand side is absorbed, leaving a multiple of
$\|\nabla_b\chi\|_\infty^2\int u^{1-p}|\nabla_b u|^2\chi^2$.
Using \eqref{eq:cutoff-weighted} and
$|\nabla_b\chi|^4\le\|\nabla_b\chi\|_\infty^2|\nabla_b\chi|^2$ gives
\begin{equation}\label{eq:cutoff-pure-powers}
\begin{aligned}
&\int\chi^4\left(|\nabla_b u|^2+\frac{|\nabla_b u|^4}{u^{p+1}}
       +u^{1-p}\sum_s|Z_su|^2\right)\\
&\quad\le C\left(\int u^{p+1}\chi^4+\|\nabla_b\chi\|_\infty^2\int u^2\chi^2
                     +\|\nabla_b\chi\|_\infty^2\int u^{3-p}|\nabla_b\chi|^2\right).
\end{aligned}
\end{equation}

We now choose two cutoffs. The first, $\phi$, localizes the defect to
a ball. The second, $\chi$, controls the flux on the support of
$\nabla_b\phi$. Take $0\le\phi\le1$ equal to one on $B_R(a)$ with compact support
in $B_{2R}(a)$, and choose $\chi=1$ for $R\le\rho(a^{-1}\circ\xi)\le2R$,
with compact support in $\{R/2<\rho(a^{-1}\circ\xi)<3R\}$.
Both cutoffs can be chosen as fixed smooth functions of
$\rho(a^{-1}\circ\xi)/R$. They are constant near the center, and
$|\nabla_b\rho|^2=|x|^2/\rho^2\le1$ away from the identity. Left invariance gives
$\|\nabla_b\phi\|_\infty+\|\nabla_b\chi\|_\infty\le C/R$. All supports lie in the solution
domain, and $\{|\nabla_b\phi|\ne0\}$ lies in
$B_{2R}(a)\setminus B_R(a)$, where $\chi=1$.
Integration by parts and Cauchy--Schwarz give
\begin{equation}\label{eq:cutoff-localization}
\begin{aligned}
&\int\phi\operatorname{div}\mathcal J_8
\\
&\quad\le C\|\nabla_b\phi\|_\infty
       \left(\int_{\{|\nabla_b\phi|\ne0\}}\operatorname{div}\mathcal J_8\right)^{1/2}
       \left(\int\chi^4\left(|\nabla_b u|^2+\frac{|\nabla_b u|^4}{u^{p+1}}
       +u^{1-p}\sum_s|Z_su|^2\right)\right)^{1/2}.
\end{aligned}
\end{equation}
Squaring \eqref{eq:cutoff-localization} leaves the defect integral over $\{|\nabla_b\phi|\ne0\}$ on the right. For the linear bound, use $\int_{\{|\nabla_b\phi|\ne0\}}\operatorname{div}\mathcal J_8
\le\int(\operatorname{div}\mathcal J_8)\chi^6$ and \eqref{eq:cutoff-defect},
which supplies a second factor $C/R$. In both estimates the remaining
integral is the left-hand side of \eqref{eq:cutoff-pure-powers}. Since
$\chi$ is supported in $\mathcal A_R(a)$, its right-hand side is bounded by
\[
C\left(\int_{\mathcal A_R(a)}u^{p+1}
       +R^{-2}\int_{\mathcal A_R(a)}u^2
       +R^{-4}\int_{\mathcal A_R(a)}u^{3-p}\right).
\]
Since $\operatorname{div}\mathcal J_8\ge0$ and $\phi=1$ on $B_R(a)$,
these estimates give the two inequalities in \eqref{eq:annular}.
The squared estimate retains the factor
$\int_{B_{2R}(a)\setminus B_R(a)}\operatorname{div}\mathcal J_8$.
All coefficients used in the absorption arguments remain strictly
positive when $n=1$.
\end{proof}

\section{Isolation and rigidity of the standard bubbles}\label{s:qcisolation}

We prove two complementary results. Rigidity identifies solutions
whose tensors $\mathsf D$ and $\mathsf E$ vanish. Isolation allows us
to pass from a limiting bubble to the solutions that approximate it.
We state the isolation theorem first.

\begin{mthm}\label{t:isolation}
Let \(n\ge1\) and let \(u_j\) be smooth positive entire solutions of \eqref{e:pde}. If \(u_j\) converges locally smoothly to a standard bubble, then \(u_j\in\mathcal B\) for all sufficiently large \(j\).
\end{mthm}

A fixed translation and dilation reduce the limiting bubble to $U_0$,
which corresponds to the constant $1$ on the sphere. Following
J.~Li~\cite[\S4]{Li}, we choose conformal parameters to remove the
coordinate components of the perturbation. If infinitely many terms
of the sequence lay outside $\mathcal B$, the normalized nonlinear
remainder along that subsequence would concentrate at the point $N$
omitted by the Cayley transform. The spherical equation forces all
coordinate moments of the remainder to vanish, precluding such
concentration. Both this argument and the rigidity theorem in
Section~\ref{s:conformal} use the identification of the conformal
orbit of $1$ with $\mathcal B$.

\subsection{Cayley transform, measure, and covariance}
We first compute the operator on the sphere corresponding to
$-\Delta_b$ under the Cayley transform and division by $U_0$.
The normalization is important because it determines the linearized
equation at the constant solution $1$.

For the calculations on the sphere, we use the quaternionic column
\(q=\overline{x}\), with conjugation taken entrywise and scalars
acting on the right. The fields \(X_\alpha\) are orthonormal for the
flat horizontal metric \(g_{H,\mathrm{flat}}\). In these coordinates
the group law and the contact form are
\[
(q,t)\circ(r,u)=(q+r,t+u+2\Im(q^*r)),\qquad \theta=dt-2\Im(q^*dq).
\]
Let \(S=S^{4n+3}\subset\mathbb H^{n+1}\) and \(N=(0,-1)\). The Cayley transform
\(\mathcal C:\QH\to S\setminus\{N\}\) has coordinates \((z,w)\) given by
\begin{equation}\label{e:cayley}
\mathcal C(q,t)=\bigl(2q(1+|q|^2+t)^{-1},\,2(1+|q|^2+t)^{-1}-1\bigr).
\end{equation}
On the sphere we use the contact form \(\eta_S=-\Im(\zeta^*d\zeta)\),
the horizontal space \(H_\zeta=\{h:\zeta^*h=0\}\), and the restriction
of the round metric to the horizontal space.

\begin{mprop}\label{p:sphereoperator}
Let \(\Delta_b^S\) be the nonpositive horizontal Laplacian on the standard unit 3-Sasakian sphere, with corresponding horizontal gradient \(\nabla_b\). For every $F\in C^\infty(S)$,
\begin{equation}\label{e:LS}
L_S=1+\frac{-\Delta_b^S}{4n(n+1)},\qquad
-\Delta_b[U_0(F\circ\mathcal C)]=U_0^p(L_S F)\circ\mathcal C.
\end{equation}
\end{mprop}

\begin{mlmm}
The map $\mathcal C$ is a diffeomorphism from $\QH$ onto $S\setminus\{N\}$.
The pullbacks of the contact form and horizontal metric satisfy
\begin{equation}\label{e:cayleycontact}
\mathcal C^*\eta_S=2(1+|q|^2-t)^{-1}\theta(1+|q|^2+t)^{-1},\qquad
\mathcal C^*g_{H,S}=\frac4{\bigl|1+|q|^2+t\bigr|^2}g_{H,\mathrm{flat}}.
\end{equation}
Normalizing round volume so that its pullback has density $U_0^{p+1}$, we obtain
\begin{equation}\label{e:sigma}
d\sigma=\frac{[16n(n+1)]^{Q/2}}{2^{4n+3}}dV_{\mathrm{round}},\qquad
\mathcal C^*d\sigma=U_0^{p+1}\,dq\,dt.
\end{equation}
\end{mlmm}
\begin{proof}
Since \(t\) is purely imaginary, \(1+|q|^2+t\) has positive real part.
The identity \(4|q|^2+\bigl|1-|q|^2-t\bigr|^2=\bigl|1+|q|^2+t\bigr|^2\) gives
\(|z|^2+|w|^2=1\). On \(S\setminus\{N\}\) the inverse is
\[
q=z(1+w)^{-1},\qquad t=2\Im\bigl((1+w)^{-1}\bigr).
\]

For \(J=\operatorname{diag}(I_{n+1},-1)\), the null lift
\[
W=(2q,1-|q|^2-t,1+|q|^2+t)^{\mathsf T}
  =(\zeta,1)^{\mathsf T}(1+|q|^2+t),
\qquad W^*JW=0,\qquad W^*JdW=-2\theta
\]
yields the contact identity in \eqref{e:cayleycontact}. For a horizontal vector
\(X\) with \(q\)-component \(h\), one has \(d(1+|q|^2+t)(X)=2q^*h\) and
\(dW(X)^*JdW(X)=4|h|^2\). Since \(\zeta^*d\zeta(X)=0\) on horizontal
vectors, the null lift gives the metric identity. Horizontal lengths scale by
\(2/\bigl|1+|q|^2+t\bigr|\), and lengths in the three contact directions scale by
\(2/\bigl|1+|q|^2+t\bigr|^2\). The round volume therefore pulls back to
\(2^{4n+3}\bigl|1+|q|^2+t\bigr|^{-Q}\,dq\,dt\), which gives \eqref{e:sigma} by the
formula for \(U_0\).
\end{proof}

Unless otherwise specified, we integrate over $S$ with respect to $d\sigma$.

\begin{proof}[Proof of Proposition~\ref{p:sphereoperator}]
Let \(F,G\in C^\infty(S)\) be supported away from \(N\). Expanding the
horizontal gradients and integrating by parts using \(-\Delta_b U_0=U_0^p\) gives
\[
\begin{aligned}
&\int_{\QH}\bigl\langle\nabla_b[U_0(F\circ\mathcal C)],
                          \nabla_b[U_0(G\circ\mathcal C)]\bigr\rangle\,d\xi\\
&\quad=\int_{\QH} U_0^2\bigl\langle\nabla_b(F\circ\mathcal C),
                                   \nabla_b(G\circ\mathcal C)\bigr\rangle\,d\xi
       +\int_{\QH}U_0^{p+1}(F\circ\mathcal C)(G\circ\mathcal C)\,d\xi .
\end{aligned}
\]
After the change of variables in \eqref{e:cayleycontact} and
\eqref{e:sigma}, the coefficient of the horizontal term is
\(4U_0^{1-p}/\bigl|1+|q|^2+t\bigr|^2=1/[4n(n+1)]\).
This proves \eqref{e:LS} for functions supported away from \(N\).
Since the identity is local on the punctured sphere, it holds for
every smooth \(F\) on \(S\).
\end{proof}

\subsection{The spherical Green operator and the linearized equation}
For the isolation argument, we need an inverse of $L_S$ on integrable
data to recover the equation at $N$. We also need to identify the
kernel of $L_S-p$, the linearized operator at $1$, to determine
which moments to eliminate by a conformal change of parameters.

\begin{mprop}\label{p:kernel}
The real distributional kernel of \(L_S-p\) is the span of the ambient real coordinate functions \(Y_1,\ldots,Y_{4n+4}\) restricted to \(S\).
\end{mprop}

\begin{mlmm}
The positive symmetric Green kernel of $L_S$ with respect to $d\sigma$ is given off the diagonal by
\begin{equation}\label{e:GS}
G_S(\zeta,\omega)=c_n\bigl[8n(n+1)\bigr]^{-2n-2}|1-\omega^*\zeta|^{-2n-2}.
\end{equation}
For distinct \(\xi,\eta\in\QH\), the spherical Green kernel and
the fundamental solution on the group are related by
\begin{equation}\label{e:GS-pullback}
G_S(\mathcal C\xi,\mathcal C\eta)
=\frac{\Gamma(\eta^{-1}\circ\xi)}{U_0(\xi)U_0(\eta)}.
\end{equation}
The integral operator $\mathcal K f(\zeta)=\int_S G_S(\zeta,\omega)f(\omega)\,d\sigma(\omega)$ satisfies
\begin{equation}\label{e:inverse}
\|\mathcal Kf\|_1\le\|f\|_1,\qquad L_S\mathcal Kf=f\quad(f\in L^1(S)).
\end{equation}
The uniqueness of the integrable distributional solution is expressed by
\begin{equation}\label{e:globalgreen}
F,f\in L^1(S):\qquad L_S F=f\text{ in }\mathcal D'(S)\quad\Longleftrightarrow\quad F=\mathcal Kf\text{ a.e.}
\end{equation}
\end{mlmm}
\begin{proof}
Write \(\xi=(q,t)\), \(\eta=(r,\tau)\), \(\zeta=\mathcal C\xi\) and
\(\omega=\mathcal C\eta\). Pairing the null lifts in \eqref{e:cayley}
gives
\[
 (1+|r|^2-\tau)(1-\omega^*\zeta)(1+|q|^2+t)
 =2\bigl(|q-r|^2+t-\tau-2\Im(r^*q)\bigr).
\]
The norm of the last parenthesis is \(\rho(\eta^{-1}\circ\xi)^2\).
Since \(U_0(\xi)=[16n(n+1)]^{n+1}\bigl|1+|q|^2+t\bigr|^{-2n-2}\) and
\(\Gamma=c_n\rho^{-4n-4}\), taking norms in this identity and substituting
in \eqref{e:GS} gives \eqref{e:GS-pullback}.
The spherical expression is positive and smooth off the diagonal,
and quaternionic conjugation gives its symmetry.

Fix \(\omega\ne N\). Theorem~\ref{t:sub-kernel} gives local integrability
at \(\omega\). For \(\psi\in C_c^\infty(S\setminus\{N\})\), the change
of measure \eqref{e:sigma} and the operator identity \eqref{e:LS} give
\[
 \int_S G_S(\zeta,\omega)L_S\psi(\zeta)\,d\sigma(\zeta)
 =\frac1{U_0(\eta)}\int_{\QH}\Gamma(\eta^{-1}\circ\xi)
       (-\Delta_b)\bigl[U_0(\psi\circ\mathcal C)\bigr](\xi)\,d\xi
 =\psi(\omega).
\]
The last equality follows from the fundamental solution identity.
Since the kernel is smooth near \(N\), the equation
\[
 L_SG_S(\cdot,\omega)=0
\]
extends across \(N\) by continuity. The test identity therefore
holds on the whole sphere.

The transitive action of \(\operatorname{Sp}(n+1)\) preserves
\(\omega^*\zeta\), the horizontal metric and \(d\sigma\), and hence
\(L_S\). Rotation gives the same identity for \(\omega=N\).

Taking \(\psi=1\) gives unit mass at every pole. For \(f\in L^1(S)\),
positivity and Tonelli's theorem then give
\[
 \int_S G_S(\zeta,\omega)\,d\sigma(\zeta)=1,\qquad
 \|\mathcal Kf\|_1\le
 \int_S |f(\omega)|\int_S G_S(\zeta,\omega)\,d\sigma(\zeta)\,d\sigma(\omega)
 =\|f\|_1 .
\]
For smooth \(\psi\), inserting the factor \(L_S\psi(\zeta)\) in the
integrand increases the upper bound by at most a factor of
\(\|L_S\psi\|_\infty\). Fubini's theorem and the test identity give
\[
 \int_S(\mathcal K f)L_S\psi\,d\sigma
 =\int_S f(\omega)\left(\int_S G_S(\zeta,\omega)L_S\psi(\zeta)\,d\sigma(\zeta)\right)d\sigma(\omega)
 =\int_S f\psi\,d\sigma .
\]
This proves \eqref{e:inverse}.

For uniqueness, fix \(\zeta\in S\) and a unit vector \(h\in H_\zeta\).
With \(e_1,e_2,e_3\) the imaginary quaternionic units, take local
horizontal fields \(X,Y_s\) with \(X(\zeta)=h\) and \(Y_s(\zeta)=he_s\).
Since \(\eta_S=-\Im(\zeta^*d\zeta)\),
\[
 \eta_S([X,Y_s])=-d\eta_S(h,he_s)=2e_s\quad\text{at }\zeta .
\]
The three brackets span \(T_\zeta S/H_\zeta\) under the identification
induced by \(\eta_S\). Thus any local horizontal frame and its brackets
span \(TS\). In a local orthonormal horizontal frame \(E_j\),
\[
 \Delta_b^S=\sum_j\bigl(E_j^2+(\operatorname{div}_{\sigma}E_j)E_j\bigr).
\]
Applying Theorem~\ref{t:sub-hypo} to \(-4n(n+1)L_S\), we conclude
that every distributional solution of \(L_S h=0\) is smooth.
Integration by parts then gives
\[
 0=\int_S\overline h L_S h\,d\sigma
 =\|h\|_2^2+\frac{\|\nabla_b h\|_2^2}{4n(n+1)} .
\]
Applying this to \(h=F-\mathcal Kf\) proves \eqref{e:globalgreen}.
\end{proof}

\begin{proof}[Proof of Proposition~\ref{p:kernel}]
By \eqref{e:LS},
\[
 (L_S-p)h=0 \quad\Longleftrightarrow\quad
 -\Delta_b^S h=4n(n+1)(p-1)h=4nh .
\]
The bracket calculation in the preceding proof allows us to apply
Theorem~\ref{t:sub-hypo} to \(\Delta_b^S+4n\). Thus \(h\in C^\infty(S)\).

The three fields \(T_s(\zeta)=\zeta e_s\) form an orthonormal basis of
the round orthogonal complement of \(H_\zeta\) in \(T_\zeta S\).
Their flows \(\zeta\mapsto\zeta\exp(te_s)\) are round isometries, so
\(\operatorname{div}_{\sigma}T_s=0\). Taking the divergence of the
horizontal and vertical parts of the round gradient gives
\[
 -\Delta_b^S=-\Delta_{\mathrm{round}}+\sum_{s=1}^3T_s^2 .
\]
The flows preserve each degree-\(k\) round harmonic space, so the
orthogonal projection \(\Pi_k\) onto that space commutes with each
\(T_s\) and hence with \(\Delta_b^S\).

Let \(f\) be a degree-\(k\) harmonic. For fixed \(\zeta\), the function
\(v\mapsto f(\zeta v)\) on the unit quaternions \(S^3\) is the
restriction of a polynomial of degree at most \(k\). Its spherical
harmonic degrees are therefore at most \(k\). With \(dv\) the round
probability measure on \(S^3\), the eigenvalues \(j(j+2)\) give
\[
 \int_{S^3}|\nabla_{v}[f(\zeta v)]|^2\,dv
 \le k(k+2)\int_{S^3}|f(\zeta v)|^2\,dv .
\]
The derivatives in the orthonormal directions \(ve_s\) are
\((T_sf)(\zeta v)\). Integrating over \(\zeta\) and using invariance of
\(d\sigma\) under right multiplication by \(v\) gives
\[
 \sum_{s=1}^3\|T_sf\|_2^2\le k(k+2)\|f\|_2^2 .
\]
Since the degree-\(k\) eigenvalue of the round Laplacian on
\(S^{4n+3}\) is \(k(k+4n+2)\), we obtain
\[
 \langle-\Delta_b^S f,f\rangle
 =k(k+4n+2)\|f\|_2^2-\sum_s\|T_sf\|_2^2
 \ge 4nk\|f\|_2^2 .
\]
For \(f=\Pi_k h\), we also have \(-\Delta_b^S f=4nf\).
The estimate therefore forces \(\Pi_k h=0\) for \(k\ge2\).
The constant component vanishes because \(4n>0\).
Completeness of the spherical harmonics now gives \(h=\Pi_1h\).
Conversely, every real coordinate \(Y_i\) has round eigenvalue \(4n+3\),
and differentiating \(Y_i(\zeta\exp(te_s))\) twice at zero gives
\(T_s^2Y_i=-Y_i\). Thus \(-\Delta_b^S Y_i=4nY_i\). The degree-one
real harmonics are exactly the restrictions of real linear functions,
as asserted.
\end{proof}

The same spectral estimate gives the local compactness needed to control the normalized perturbation away from $N$.

\begin{mlmm}\label{l:spherelocalcompact}
Let $K_0,K_1$ be compact subsets of $S$ with $K_0\subset\operatorname{int}K_1$.
Suppose that $f_j$ are smooth near $K_1$ and that both $f_j$ and
$(L_S-p)f_j$ are bounded in $L^2(K_1)$. Then the restrictions
$f_j|_{K_0}$ form a precompact set in $L^2(K_0)$.
\end{mlmm}
\begin{proof}
Choose $\chi$ supported in $\operatorname{int}K_1$ and equal to $1$ near $K_0$. Integration by parts gives
\[
 \int_S|\nabla_b(\chi f_j)|^2
 =\int_S\chi^2 f_j(-\Delta_b^S)f_j+\int_S|\nabla_b\chi|^2 f_j^2 .
\]
By \eqref{e:LS} and the assumed $L^2$ bounds, the right-hand side
is uniformly bounded. Applying the preceding spectral estimate and
using the commutation of $\Pi_k$ with $-\Delta_b^S$, we find
\[
 \sum_{k\ge0} (1+k)\|\Pi_k(\chi f_j)\|_2^2
 \le \|\chi f_j\|_2^2+\frac{1}{4n}\int_S|\nabla_b(\chi f_j)|^2 \le C.
\]
The harmonics of degree at most $m$ span a finite-dimensional space,
and the squared $L^2$ norm of the tail is at most $C/(1+m)$.
Thus $\chi f_j$ is precompact in $L^2(S)$. Restricting to $K_0$
proves the claim.
\end{proof}

\subsection{Conformal action and the bubble family}\label{s:conformal}
We now identify the conformal orbit of $1$ on the sphere with
the family of bubbles on the group. This identification lets us
recognize the solutions for which both torsion components vanish.

\begin{mthm}\label{t:rigidity}
Let $n\ge1$ and let $u$ be a smooth positive entire solution of
\eqref{e:pde}. If \(\mathsf D=\mathsf E=0\), then \(u\in\mathcal B\).
In particular, the same conclusion holds if
\(\operatorname{div}\mathcal J_8[u]\equiv0\).
\end{mthm}

On the right quaternionic vector space \(\mathbb H^{n+2}\), let
\(J=\operatorname{diag}(I_{n+1},-1)\) be the matrix of the Hermitian form
\((X,Y)\mapsto X^*JY\) of signature \((n+1,1)\), where \(^*\) denotes
conjugate transpose. The group preserving this form is
\[
\operatorname{Sp}(n+1,1)
=\{M\in\operatorname{GL}_{n+2}(\mathbb H):M^*JM=J\}.
\]
Write \(M=\begin{pmatrix}A&b\\c^*&d\end{pmatrix}\) relative to
\(\mathbb H^{n+2}=\mathbb H^{n+1}\oplus\mathbb H\), so that
\(A\) is an \((n+1)\times(n+1)\) quaternionic matrix,
\(b,c\in\mathbb H^{n+1}\) are columns, and \(d\in\mathbb H\).
Each \(\zeta\in S\) represents the null line spanned by \((\zeta,1)^{\mathsf T}\).
Applying \(M\) to this column and normalizing its last coordinate to \(1\)
gives the action on \(S\),
\[
\phi_M(\zeta)=(A\zeta+b)(c^*\zeta+d)^{-1}.
\]

\begin{mlmm}
For every \(M\in\operatorname{Sp}(n+1,1)\), \(F\in C^\infty(S)\), and \(\zeta\in S\),
\begin{equation}\label{e:covariance}
L_S\!\left[\,|c^*\omega+d|^{-2n-2}F(\phi_M(\omega))\,\right](\zeta)
=|c^*\zeta+d|^{-2n-4}(L_S F)(\phi_M(\zeta)).
\end{equation}
If \(F\) is positive, \(F,F^p\in L^1(S)\), and \(L_S F=F^p\) in distributions,
then \(\zeta\mapsto |c^*\zeta+d|^{-2n-2}F(\phi_M(\zeta))\) satisfies
the same equation and integrability conditions.
\end{mlmm}
\begin{proof}
The last diagonal entry of \(MJM^*=J\) gives \(|d|^2-|c|^2=1\).
Thus \(|c^*\zeta|\le |c|<|d|\) on \(S\), and \(\phi_{M^{-1}}\) is the smooth
inverse of \(\phi_M\). Pairing the lifts of \(\omega\) and \(\zeta\) using
\(M^*JM=J\) gives
\begin{equation}\label{e:twopoint}
1-\phi_M(\omega)^*\phi_M(\zeta)
=\bigl(\overline{c^*\omega+d}\bigr)^{-1}(1-\omega^*\zeta)(c^*\zeta+d)^{-1}.
\end{equation}
The contact form, horizontal metric, and volume transform at \(\zeta\) according to
\begin{equation}\label{e:weight}
\begin{aligned}
(\phi_M^*\eta_S)_\zeta
  &=\bigl(\overline{c^*\zeta+d}\bigr)^{-1}(\eta_S)_\zeta(c^*\zeta+d)^{-1},\\
(\phi_M^*g_H)_\zeta&=|c^*\zeta+d|^{-2}(g_H)_\zeta,\qquad
\operatorname{Jac}_\sigma\phi_M(\zeta)=|c^*\zeta+d|^{-Q}.
\end{aligned}
\end{equation}
For the identification of the qc conformal group of the standard
sphere with \(\operatorname{PSp}(n+1,1)\), see
\cite[\S8.3, Theorem~8.5 and the end of its proof]{IVsurvey}
and \cite[\S\S2.3--2.4, (2.21) and Proposition~2.2]{ShiWang}.

By \eqref{e:GS} and \eqref{e:twopoint}, for \(\zeta\ne\omega\),
\[
G_S(\phi_M(\zeta),\phi_M(\omega))
=|c^*\zeta+d|^{2n+2}|c^*\omega+d|^{2n+2}G_S(\zeta,\omega).
\]
Changing variables in the Green integral by \eqref{e:weight} and using
\(Q=4n+6\), we obtain, for \(f\in L^1(S)\) and almost every \(\zeta\),
\[
\mathcal K\!\left[\, |c^*\omega+d|^{-2n-4}f(\phi_M(\omega))\,\right](\zeta)
=|c^*\zeta+d|^{-2n-2}(\mathcal Kf)(\phi_M(\zeta)).
\]
For smooth \(F\), take \(f=L_S F\) and apply \eqref{e:globalgreen} to obtain
\eqref{e:covariance}. For a distributional solution with \(F,F^p\in L^1(S)\),
take \(f=F^p\), so that \(\mathcal Kf=F\) by \eqref{e:globalgreen}.
The transformed function and its \(p\)-th power are integrable since
\(\phi_M\) is a diffeomorphism and \(|c^*\zeta+d|\) is bounded above and
away from zero on \(S\). As \((2n+2)p=2n+4\), the last display expresses
the transformed function as \(\mathcal K\) applied to its \(p\)-th power.
Equation \eqref{e:globalgreen} gives its distributional equation.
\end{proof}

\begin{mlmm}
Under the correspondence $F\mapsto U_0(F\circ\mathcal C)$, the qc conformal orbit of $1$ is exactly $\mathcal B$. The weights
\[
 B_v(\zeta)=(1-|v|^2)^{n+1}|1+v^*\zeta|^{-2n-2},
 \qquad v\in\mathbb H^{n+1},\quad |v|<1,
\]
parametrize this orbit on the sphere. Their derivatives at $v=0$ span $\ker(L_S-p)$.
\end{mlmm}
\begin{proof}
For \(v\in\mathbb H^{n+1}\) with \(|v|<1\), take
\begin{gather*}
a_v=(1-|v|^2)^{-1/2},\quad A_v=I+\frac{a_v^2}{a_v+1}vv^*,\qquad
M_v=\begin{pmatrix}A_v&a_vv\\a_vv^*&a_v\end{pmatrix},\\
|a_vv^*\zeta+a_v|^{-2n-2}=B_v(\zeta),\qquad
\left.\frac d{dt}B_{tv_0}\right|_{t=0}=-(2n+2)\Re(v_0^*\zeta).
\end{gather*}
The relations \(A_vv=a_vv\) and \(A_v^2=I+a_v^2vv^*\) imply
\(M_v^*JM_v=J\). The weights depend smoothly on \(v\) near zero.
By the derivative formula above, their derivatives at zero span
the kernel described in Proposition~\ref{p:kernel}.

Conversely, every matrix $M$ satisfying $M^*JM=J$ has weight \(B_v\) for \(v=c\overline d^{-1}\), since
\(c^*\zeta+d=d(1+v^*\zeta)\) and \(1-|v|^2=|d|^{-2}\).
Write \(v=(\beta,\gamma)\in\mathbb H^n\times\mathbb H\) and set
\[
\begin{gathered}
h=1-\overline\gamma,\quad k=h^{-1}(1+\overline\gamma),\quad
q_0=-\beta(1-\gamma)^{-1},\\
t_0=-\Im k,\qquad \lambda^2=\frac{1-|\beta|^2-|\gamma|^2}{|1-\gamma|^2}>0.
\end{gathered}
\]
Expanding in the indicated quaternionic order gives
\[
1+v^*\mathcal C(q,t)=h\,[|q|^2+t+k-2q_0^*q](1+|q|^2+t)^{-1}.
\]
The bracket has real part \(\lambda^2+|q-q_0|^2\) and imaginary part \(t-t_0-2\Im(q_0^*q)\). Thus
\begin{equation}\label{e:orbit}
U_0(B_v\circ\mathcal C)=
\frac{[16n(n+1)]^{n+1}\lambda^{2n+2}}{[(\lambda^2+|q-q_0|^2)^2+|t-t_0-2\Im(q_0^*q)|^2]^{n+1}}
=U_{(q_0,t_0),\lambda}.
\end{equation}
Here the center $(q_0,t_0)$ is expressed in the $(q,t)$-coordinates of \eqref{e:cayley}. Conversely, for \(q_0\in\mathbb H^n\), \(t_0\in\Im\mathbb H\), and \(\lambda>0\), set
\[
k=|q_0|^2+\lambda^2-t_0,\quad
\overline\gamma=(k-1)(k+1)^{-1},\quad h=2(k+1)^{-1},\quad \beta=-q_0\overline h.
\]
Then \(1-|v|^2=4\lambda^2/|k+1|^2>0\), and the forward formulas recover \(q_0,t_0,\lambda\). Hence the qc conformal orbit of \(1\) corresponds exactly to \(\mathcal B\) on the group.
\end{proof}

For the family $M_v$ write $\phi_v=\phi_{M_v}$ and denote its weighted action by
\[
 \mathcal A_v F=B_v(F\circ\phi_v).
\]
In particular, $\mathcal A_v1=B_v$.

\begin{proof}[Proof of Theorem~\ref{t:rigidity}]
At \(\lambda=8\), all coefficients in \eqref{sem:u-SOS} are nonnegative.
Thus vanishing of the divergence implies \(\mathsf D=\mathsf E=0\).
It suffices to assume that these two tensors vanish. Set \(w=u^{1-p}\)
and rescale the flat qc form and horizontal metric by the same factor,
\[
 \eta_0=\theta/2,\qquad \widehat\eta=(2w)^{-1}\eta_0,\qquad
 \widehat g_H=(2w)^{-1}g_{H,\mathrm{flat}} .
\]
The identity map from the flat group to the group with this rescaled
structure is qc conformal. To identify the new structure locally
with the standard sphere up to scale, we compute its torsion and
scalar curvature. The horizontal chain rule gives
\[
 \begin{aligned}
 \nabla_b w&=-(p-1)u^{-p}\nabla_b u,\\
 (\nabla_b^2 w)^{\mathrm{sym}}
 &=-(p-1)u^{-p}(\nabla_b^2 u)^{\mathrm{sym}}
 +p(p-1)u^{-p-1}\nabla_b u\otimes\nabla_b u .
 \end{aligned}
\]
Taking the two projections from Theorem~\ref{thm:sos} and the trace,
using \(p-2(p-1)=2-p\), \(p/(p-1)=n+2\), and \eqref{e:pde}, gives
\[
 \begin{aligned}
 P_-(\nabla_b^2 w)^{\mathrm{sym}}&=-(p-1)u^{-p}\mathsf D,\\
 P_3\!\left(\overset{\circ}{(\nabla_b^2 w)^{\mathrm{sym}}}-2w^{-1}\overset{\circ}{(\nabla_b w\otimes\nabla_b w)}\right)
     &=-(p-1)u^{-p}\mathsf E,\\
 \Delta_b w&=(p-1)+(n+2)w^{-1}|\nabla_b w|^2 .
 \end{aligned}
\]

In the \(x\)-coordinates,
\((\eta_0)_s=\tfrac12dt_s+(J_sx)\cdot dx\), so
\(d(\eta_0)_s(X,Y)=2\langle J_sX,Y\rangle\) on horizontal vectors
and \(d(\eta_0)_s(Z_t,\cdot)=0\). Define
\(\widehat Z_s=2wZ_s+J_s\nabla_b w\). Differentiating the rescaled form gives,
for horizontal \(X\),
\[
 \widehat\eta_t(\widehat Z_s)=\delta_{ts},\qquad
 d\widehat\eta_t(\widehat Z_s,X)
 =w^{-1}\langle(J_tJ_s+\delta_{ts}I)\nabla_b w,X\rangle .
\]
Since \(J_s^2=-I\) and \(J_tJ_s=-J_sJ_t\) for \(s\ne t\), this gives
\[
 d\widehat\eta_s(\widehat Z_s,X)=0,\qquad
 d\widehat\eta_t(\widehat Z_s,X)=-d\widehat\eta_s(\widehat Z_t,X)\quad(s\ne t).
\]
Together with \(\widehat\eta_t(\widehat Z_s)=\delta_{ts}\), these identities
characterize the three Reeb fields and ensure that the Biquard connection
is defined also in dimension seven.

The flat Biquard connection makes \(X_\alpha\) parallel, so its horizontal
Hessian has entries \(X_\alpha X_\beta w\). Its skew part is
\(\sum_s(Z_sw)J_s\) by \eqref{eq:brackets}, and \(P_3J_s=0\) by the
quaternionic relations. Thus the symmetric and trace-free projections in
the torsion change formulas \cite[(5.5)--(5.6)]{IMVMemoirs} give the
two horizontal tensors of the Biquard torsion in the flat frame as
\[
 \begin{aligned}
 \widehat T^0&=w^{-1}P_-(\nabla_b^2 w)^{\mathrm{sym}}=-\frac{p-1}{u}\mathsf D=0,\\
 \widehat U&=(2w)^{-1}P_3\!\left(\overset{\circ}{(\nabla_b^2 w)^{\mathrm{sym}}}-2w^{-1}\overset{\circ}{(\nabla_b w\otimes\nabla_b w)}\right)
            =-\frac{p-1}{2u}\mathsf E=0 .
 \end{aligned}
\]
By \cite[Proposition~4.2]{IMVMemoirs}, these two torsion components
vanish precisely when the structure is qc-Einstein, that is, when
the horizontal Ricci tensor is a scalar multiple of the horizontal
metric. For \(n=1\), the trace-free
\(P_3\) component vanishes identically, since averaging \(z\otimes z\)
over \(z,J_1z,J_2z,J_3z\) gives \(|z|^2I/4\), and rank-one
symmetric tensors span the symmetric matrices. Since the flat scalar
curvature is zero, the scalar change formula
\cite[(5.8)]{IMVMemoirs} and the trace identity above yield
\[
 \widehat{\operatorname{Scal}}
 =8(n+2)\bigl(\Delta_b w-(n+2)w^{-1}|\nabla_b w|^2\bigr)
 =\frac{8(n+2)}{n+1}>0 .
\]

The conformal class is qc flat because \(\widehat\eta=(2w)^{-1}\eta_0\).
By \cite[Theorem~4.9]{IMVMemoirs}, the qc-Einstein condition and
constancy of the scalar curvature imply that the Reeb distribution
is integrable, including in dimension seven. We can therefore apply
the local classification for positive qc scalar curvature in
\cite[Appendix, Theorem~6.1]{IMVHypersurfaces}. On a connected
neighborhood of each point, we obtain a local qc homothety \(F\)
satisfying, for some \(\kappa>0\),
\[
 F^*g_{H,S}=\kappa(2w)^{-1}g_{H,\mathrm{flat}}
           =\tfrac{\kappa}{2} u^{p-1} g_{H,\mathrm{flat}} .
\]

After a sphere rotation and restriction of the neighborhood, \(F\)
takes values in \(S\setminus\{N\}\). By \eqref{e:cayleycontact},
\(\mathcal C^{-1}\circ F\) is a smooth contact diffeomorphism onto its
image whose differential acts by similarities on the horizontal spaces.
It is therefore conformal in the Carnot sense. The group \(\QH\) is the
quaternionic Iwasawa group of \(\operatorname{Sp}(n+1,1)\).
The local conformal mapping theorem \cite[Theorem~4.1(ii)]{CowlingOttazzi}
on a connected open subset of this group now gives
\(F=\phi_M\circ\mathcal C\) there for some \(M\in\operatorname{Sp}(n+1,1)\).
Comparing horizontal metrics by \eqref{e:cayleycontact} and
\eqref{e:weight} yields
\[
 \tfrac{\kappa}{2} u(q,t)^{p-1}
 =\frac{4}{\bigl|1+|q|^2+t\bigr|^2\,|c^*\mathcal C(q,t)+d|^2}
 =\frac{\bigl[U_0(q,t)\,|c^*\mathcal C(q,t)+d|^{-2n-2}\bigr]^{p-1}}{4n(n+1)} .
\]
By \eqref{e:orbit}, \(u=A U_{a,\lambda}\) on this neighborhood for a
constant \(A>0\). Both functions \(u\) and \(U_{a,\lambda}\) solve
\eqref{e:pde}, so \(AU_{a,\lambda}^p=A^pU_{a,\lambda}^p\), giving
\(A=1\). Thus \(u\) agrees near each point with a bubble. The bubble
formula \eqref{e:orbit} is real analytic in the group coordinates
because its denominator is strictly positive. Hence \(u\) is real
analytic on \(\QH\). The identity theorem on this connected group
extends any one local identity \(u=U_{a,\lambda}\) to all of \(\QH\).
\end{proof}

\subsection{The equation on the whole sphere}
The Cayley transform initially gives an equation only on
$S\setminus\{N\}$. To test it against the coordinate functions we
need the equation on all of $S$. We obtain this extension from the
Green representation on the group. The Morrey bound then controls
convergence near $N$.

\begin{mprop}\label{p:wholesphere}
Let $u$ be a smooth positive entire solution of \eqref{e:pde}. Define $F(\mathcal C\xi)=u(\xi)/U_0(\xi)$ and set $F(N)=1$. Then $F,F^p\in L^1(S)$ and $L_S F=F^p$ in $\mathcal D'(S)$.
\end{mprop}
\begin{proof}
The change of measure and Proposition~\ref{p:reciprocity} give
\begin{equation}\label{e:integrablefactor}
\int_S F\,d\sigma=\int_\QH U_0^pu
=\int_\QH U_0u^p=\int_SF^p\,d\sigma<\infty.
\end{equation}
Changing variables in \eqref{e:riesz} and using \eqref{e:GS-pullback}, we obtain
\[
\mathcal K(F^p)(\mathcal C\xi)=\frac1{U_0(\xi)}\int_\QH\Gamma(\eta^{-1}\circ\xi)u(\eta)^p\,d\eta=F(\mathcal C\xi).
\]
This identity holds pointwise on $S\setminus\{N\}$ and therefore almost
everywhere on $S$, since $\sigma(\{N\})=0$. Both sides belong to
$L^1(S)$ by \eqref{e:integrablefactor} and \eqref{e:inverse}.
It follows from \eqref{e:globalgreen} that \(L_S F=F^p\) in
\(\mathcal D'(S)\), including at \(N\).
\end{proof}

\begin{mlmm}\label{l:sphericalconvergence}
Let $u_j$ be smooth positive entire solutions of \eqref{e:pde} converging locally smoothly to $U_0$. Then their spherical factors $F_j$ converge to $1$ in $L^1(S)$ and locally smoothly on $S\setminus\{N\}$.
\end{mlmm}
\begin{proof}
On a gauge annulus \(\{R\le\rho<2R\}\), \eqref{e:morrey} and H\"older's inequality give
\[
\int_{\{R\le\rho<2R\}}u_j
\le CR^{(2n+2)/p+Q(1-1/p)}=CR^{2n+4}.
\]
Since \(U_0^p\le C\rho^{-(Q+2)}\) for \(\rho\ge1\), summation over dyadic annuli yields
\begin{equation}\label{e:weightedtail}
\sup_j\int_{\{\rho\ge R\}}U_0^pu_j\le CR^{-2n-4}\quad(R\ge1).
\end{equation}
Local convergence, the uniform tail estimate, and integrability of \(U_0^{p+1}\) give
\[
\|F_j-1\|_{L^1(S)}=\int_\QH U_0^p|u_j-U_0|\longrightarrow0.
\]
On $S\setminus\{N\}$ the convergence is also locally smooth, by the Cayley transform.
\end{proof}

\subsection{Conformal modulation and concentration of the remainder}
\begin{mlmm}\label{l:isolationcore}
Suppose \(F_j>0\) almost everywhere, \(F_j,F_j^p\in L^1(S)\), and \(L_S F_j=F_j^p\) in \(\mathcal D'(S)\). If \(F_j\to1\) in \(L^1(S)\) and locally smoothly on \(S\setminus\{N\}\), then \(F_j\) belongs to the qc conformal orbit of \(1\) for all sufficiently large \(j\).
\end{mlmm}
\begin{proof}
We first choose the conformal parameters to make the moments of the
perturbation vanish against every element of $\ker(L_S-p)$. Write
\(V=\sigma(S)\). By spherical symmetry,
\[
\int Y_i=0,\qquad \int Y_i Y_l=\frac{V}{4n+4}\delta_{il}.
\]
For real \(H\in L^1(S)\) define the moment map
\[
\mathfrak m_i(v,H)=\int Y_i(\mathcal A_v H-1)
=\int Y_i(\phi_v^{-1}y)B_v(\phi_v^{-1}y)^{-p}H(y)\,d\sigma(y).
\]
For \(v\) in a small closed neighborhood of zero, the kernel on the
right and its parameter derivatives are uniformly bounded and depend
continuously on \(v\) in the \(C^0\) norm. Hence \(\mathfrak m\) is
\(C^1\) near \((0,1)\) in \(\mathbb R^{4n+4}\times L^1(S;\mathbb R)\).
For increments \((a,h)\), the remainder is
\(\|H\|_1o(|a|)+O(|a|\|h\|_1)\). Since
\(D_v\mathfrak m(0,1)=-(V/2)I\) is invertible, the implicit function
theorem gives \(v_j\to0\) such that
\begin{equation}\label{e:modulation}
H_j=\mathcal A_{v_j} F_j,\qquad \int Y_i(H_j-1)=0\quad(1\le i\le 4n+4).
\end{equation}

Changing variables in the definition of $\mathcal A_v$ gives \(\|\mathcal A_v H\|_1\le C\|H\|_1\) and \(\int|\mathcal A_v H|^p\le C\int|H|^p\), since the resulting weights \(B_v^{-p}\) and \(B_v^{-1}\) are uniformly bounded there. Thus \(H_j,H_j^p\in L^1\), \(L_S H_j=H_j^p\), and
\(\|H_j-1\|_1\le C\|F_j-1\|_1+V\|B_{v_j}-1\|_\infty\to0\).
The only possible exceptional point is now \(N_j=\phi_{v_j}^{-1}N\to N\).
For any compact subset of \(S\setminus\{N\}\), its images under
\(\phi_{v_j}\) eventually lie in a fixed compact subset of the same
punctured sphere. The chain rule thus gives \(H_j\to1\) locally
smoothly away from \(N\).

Set $w_j=H_j-1$. The remainder after linearization is
$R(t)=R_p(t)=(1+t)^p-1-pt$. Strict convexity and the bounds on the
ratios below give constants \(c,C>0\) such that
\begin{equation}\label{e:convexbounds}
\begin{aligned}
R(t)&\ge ct^2&&(-1<t\le1),&R(t)&\ge ct^p&&(t>1),\\
R(t)&\le Ct^2&&(|t|\le1/2),&R(t)&=0&\Longleftrightarrow&\ t=0.
\end{aligned}
\end{equation}
Indeed, \(R(t)/t^2\) extends continuously to \(0\) with value
\(p(p-1)/2\) and tends to \(p-1\) as \(t\downarrow-1\), while
\(R(t)/t^p\to1\) as \(t\to\infty\). Testing the spherical equation
against \(1\) gives \(\int H_j^p=\int H_j\), whence
\begin{equation}\label{e:epsilon}
\varepsilon_j=\int R(w_j)=(p-1)\left(V-\int H_j\right)\ge0,\qquad \varepsilon_j\to0.
\end{equation}
If \(\varepsilon_j=0\), then \(H_j=1\) almost everywhere, as desired.

We next test the equation against the coordinate functions.
This gives moment identities for the nonlinear remainder itself.
Since $L_S Y_i=pY_i$ and $\int_S Y_i\,d\sigma=0$, we find
\begin{equation}\label{e:barycenter}
 \begin{aligned}
 \int_S Y_i H_j^p\,d\sigma
   &=\int_S (L_S Y_i)H_j\,d\sigma=p\int_S Y_i H_j\,d\sigma,\\
 \int_S Y_i R(w_j)\,d\sigma
   &=\int_S Y_i\bigl(H_j^p-pH_j+p-1\bigr)\,d\sigma=0.
 \end{aligned}
\end{equation}
These identities hold independently of the choice of conformal
parameters in \eqref{e:modulation}. They also follow by differentiating
the reciprocity pairing with $B_v$ at $v=0$.

Suppose that \(\varepsilon_j>0\) for infinitely many indices.
Passing to this subsequence and discarding finitely many terms, we
may assume \(0<\varepsilon_j\le1\). Define
\[
g_j=\frac{w_j}{\sqrt{\varepsilon_j}},\qquad
d\mu_j=\frac{R(w_j)}{\varepsilon_j}d\sigma.
\]
Here $g_j$ is the normalized perturbation, and $\mu_j$ is a probability
measure by \eqref{e:epsilon}. For any measurable \(E\), we estimate
the integral over the regions \(w_j\le1\) and \(w_j>1\) separately.
By \eqref{e:convexbounds} and H\"older's inequality,
\begin{equation}\label{e:UI}
\int_E|g_j|\le C\sigma(E)^{1/2}
+C\varepsilon_j^{1/p-1/2}\sigma(E)^{1-1/p}
\le C\bigl[\sigma(E)^{1/2}+\sigma(E)^{1-1/p}\bigr].
\end{equation}
The last inequality uses \(1<p\le2\). Thus the sequence is bounded
and uniformly integrable in \(L^1\). By the Dunford--Pettis and
Eberlein--\v{S}mulian theorems, every subsequence has a further
subsequence converging weakly in \(L^1\). The normalized equation reads
\begin{equation}\label{e:linearized}
(L_S-p)g_j=\sqrt{\varepsilon_j}\mu_j\quad\text{in }\mathcal D'(S).
\end{equation}
When tested against a smooth function \(\psi\), the right-hand side
is bounded in absolute value by \(\sqrt{\varepsilon_j}\|\psi\|_\infty\).
Every weak \(L^1\) limit \(g\) therefore satisfies \((L_S-p)g=0\).
By Proposition~\ref{p:kernel}, $g$ is a linear combination of the
coordinate functions. But \eqref{e:modulation} gives
$\int_S Y_i g_j\,d\sigma=0$ for each $i$, and these identities pass to
the weak limit since the $Y_i$ are bounded. Thus $g=0$. As the same
argument applies to every subsequence, \(g_j\rightharpoonup0\) in \(L^1\).

Fix \(K_0\subset\operatorname{int}K_1\Subset S\setminus\{N\}\). As \(w_j\to0\) uniformly on \(K_1\), \eqref{e:convexbounds} gives \(\|g_j\|_{L^2(K_1)}\le C\) for large \(j\), and
\[
|(L_S-p)g_j|=\frac{R(w_j)}{\sqrt{\varepsilon_j}}
\le C|w_j||g_j|,\qquad \|(L_S-p)g_j\|_{L^2(K_1)}\to0.
\]
Lemma~\ref{l:spherelocalcompact} gives precompactness in \(L^2(K_0)\).
The weak \(L^1\) convergence forces every strong limit to be zero,
so \(g_j\to0\) in \(L^2(K_0)\). The quadratic upper bound now gives
\(\mu_j(K_0)\le C\int_{K_0}g_j^2\to0\). Since this holds on every
compact set away from \(N\), the probability measures concentrate at \(N\),
\begin{equation}\label{e:concentration}
\mu_j\rightharpoonup\delta_N.
\end{equation}
Set $\Psi_N(\zeta)=\sum_i Y_i(N)Y_i(\zeta)$. Then $\Psi_N(N)=1$.
Combining \eqref{e:barycenter} with \eqref{e:concentration} yields
the contradiction
\[
 0=\int_S\Psi_N\,d\mu_j\longrightarrow\Psi_N(N)=1.
\]
Hence $H_j=1$ almost everywhere for all sufficiently large $j$. Inverting the conformal action puts $F_j$ in the orbit of $1$, with pointwise equality on $S\setminus\{N\}$ by continuity.

\end{proof}

\begin{proof}[Proof of Theorem~\ref{t:isolation}]
If the limit is \(U_{a,\lambda}\), applying \(T_{a,\lambda}\) to
each term of the sequence reduces the limit to \(U_0\).
Proposition~\ref{p:wholesphere} gives the equation for the factors
$F_j$ on all of $S$, and Lemma~\ref{l:sphericalconvergence} gives
both modes of convergence required in Lemma~\ref{l:isolationcore}.
Thus $F_j$ lies in the conformal orbit of $1$ for all sufficiently
large $j$. Identifying this orbit by \eqref{e:orbit} and undoing
the normalization by \eqref{e:bubbleaction} proves the theorem.
\end{proof}

\section{Defect quantization and descent of the growth exponent}\label{s:descent}

We follow the quantization and descent argument of
J.~Li~\cite[\S\S6--7]{Li}. The key is to estimate the critical
integral in terms of the defect and, conversely, the defect in
terms of the critical integral. In the second estimate we must
also control the two lower powers of \(u\) in \eqref{eq:annular}.
For these terms, H\"older's inequality and volume growth suffice.

For each center $a$, write $J_a(R)=\int_{B_R(a)}\operatorname{div}\mathcal J_8[u]$.
If $v=T_{a,\mu}u$, the derivatives $\nabla_b v$, $\nabla_b^2 v$, $Z_s v$, and $\nabla_b Z_s v$ scale by $\mu^{2n+3}$, $\mu^{2n+4}$, $\mu^{2n+4}$, and $\mu^{2n+5}$, respectively, followed by composition with $a\circ\delta_\mu$. Hence $\mathsf D,\mathsf E,\mathsf T$ have degree $2n+4$, and the vectors in \eqref{sem:u-Q} and the tensor $\mathsf C$ have degree $4n+7$. Because $u^{p+1}$ has degree $Q$, each term in \eqref{sem:u-SOS} has degree $Q+2$. Thus
\begin{equation}\label{e:Mscale}
 \operatorname{div}\mathcal J_8[v](\xi)
 =\mu^{Q+2}\operatorname{div}\mathcal J_8[u](a\circ\delta_\mu\xi).
\end{equation}
Formula~\eqref{sem:u-SOS} also shows that if positive solutions
converge locally smoothly to a positive solution, then their defects
converge uniformly on compact sets.

For \(D>0\), write \(\mathcal E(D)\) for the assertion that there exists a constant \(C_D\) such that
\begin{equation}\label{eq:energy}
\sup_{a\in\QH}\int_{B_R(a)}u^{p+1}\le C_DR^D\qquad(R\ge1).
\end{equation}
The critical growth exponent for this argument is $D=2$.
As we show below, $\mathcal E(D)$ and the annular estimate imply
$J_a(R)\le C R^{D-2}$ for $R\ge1$. For $D<2$, the bound tends
to zero, so the nonnegative, nondecreasing function $J_a$ vanishes
identically. At $D=2$, boundedness and monotonicity imply
$J_a(2R)-J_a(R)\to0$. The squared estimate in \eqref{eq:annular}
then forces $J_a$ to vanish in this case as well.

\begin{mthm}\label{thm:descent}
Every bounded smooth positive entire solution of \eqref{e:pde} is a
standard bubble. More precisely, every bounded solution in this class
satisfies \(\mathcal E(2n+2)\), and every smooth positive entire
solution outside $\mathcal B$ satisfies the implication
\[
2<D\le 2n+2,\ \mathcal E(D)\quad\Longrightarrow\quad
\mathcal E\left(\frac{n+1}{n+2}D\right).
\]
For any smooth positive entire solution, \(\mathcal E(D)\) with
\(0<D\le2\) implies \(\operatorname{div}\mathcal J_8[u]\equiv0\).
The successive exponents
\[
{D_k=(2n+2)\left(\frac{n+1}{n+2}\right)^k}
\]
reach the range \(D_k\le2\) in finitely many steps.
\end{mthm}

\subsection{Doubling and a lower bound at the natural scale}
\begin{mlmm}\label{lem:doubling}
Let \(h>0\) be locally bounded on a metric space with compact closed balls. Given \(x\) and \(k>0\), there is a point \(y\) such that
\[
h(y)\ge h(x),\qquad d(x,y)\le\frac{2k}{h(x)},\qquad
h\le2h(y)\text{ on }B_{k/h(y)}(y).
\]
\end{mlmm}
\begin{proof}
If the last bound holds at \(x\), take \(y=x\). Otherwise take \(x_1\in B_{k/h(x)}(x)\) with \(h(x_1)>2h(x)\) and repeat. If the process continues indefinitely, then \(h(x_j)>2^jh(x)\) and
\[
d(x,x_j)<\sum_{i=0}^{j-1}\frac{k}{h(x_i)}
\le\frac{k}{h(x)}\sum_{i=0}^{j-1}2^{-i}<\frac{2k}{h(x)}.
\]
All the points lie in a single compact ball. Local boundedness and
a finite covering give a uniform upper bound for \(h\) on that ball,
contradicting \(h(x_j)>2^jh(x)\). Thus the process stops at a point
\(y\) with the stated properties.
\end{proof}

We now combine rigidity and isolation to get a uniform lower bound
for the integrated defect. The normalization fixes the value of the
solution at the identity and bounds it on a ball of fixed radius.

\begin{mlmm}\label{lem:quantum}
There are \(k>0\) and \(\varepsilon>0\) such that every smooth positive entire solution \(v\notin\mathcal B\) with
\[
v(e)=1,\qquad 0<v\le2^{2n+2}\text{ on }B_k(e)
\]
satisfies \(\int_{B_k(e)}\operatorname{div}\mathcal J_8[v]\ge\varepsilon\).
\end{mlmm}
\begin{proof}
Otherwise, for each integer \(j\ge1\) there is a nonbubble \(v_j\) with
\[
v_j(e)=1,\quad v_j\le2^{2n+2}\text{ on }B_j(e),\quad
\int_{B_j(e)}\operatorname{div}\mathcal J_8[v_j]<1/j.
\]
By Proposition~\ref{p:compact}, a subsequence converges locally
smoothly to a bounded positive entire solution \(v_\infty\).
On any fixed ball \(B_R(e)\), the integral of the defect is at most
\(1/j\) for \(j\ge R\), by nonnegativity. Since the defects converge
uniformly on compact sets, \(\int_{B_R(e)}\operatorname{div}\mathcal J_8[v_\infty]=0\)
for every \(R\). Thus \(\operatorname{div}\mathcal J_8[v_\infty]\equiv0\).
Rigidity (Theorem~\ref{t:rigidity}) gives \(v_\infty\in\mathcal B\).
Isolation (Theorem~\ref{t:isolation}) then gives \(v_j\in\mathcal B\)
for all sufficiently large indices in the subsequence, a contradiction.
\end{proof}

Fix a solution $u\notin\mathcal B$ and set $s(x)=u(x)^{1/(2n+2)}$.
Rescaling about $x$ at scale $s(x)^{-1}$ normalizes the value of
the solution to one. To obtain the local upper bound as well, we
allow the center of rescaling to move. Given \(x\), apply
Lemma~\ref{lem:doubling} to $s$ with \(k\) from Lemma~\ref{lem:quantum}.
For the resulting point \(y\), set \(\mu=s(y)^{-1}\) and \(v=T_{y,\mu}u\).
Then \(v(e)=1\), \(v\le2^{2n+2}\) on \(B_k\), and \(v\notin\mathcal B\)
by \eqref{e:bubbleaction}. By \eqref{e:Mscale} and the scaling of Haar measure,
\[
\int_{B_k(e)}\operatorname{div}\mathcal J_8[v]\,d\zeta
=\mu^2\int_{B_{k\mu}(y)}\operatorname{div}\mathcal J_8[u].
\]
Lemma~\ref{lem:quantum} therefore gives
\begin{equation}\label{eq:quantum-local}
\int_{B_{k/s(y)}(y)}\operatorname{div}\mathcal J_8[u]\ge\varepsilon s(y)^2.
\end{equation}
Since \(s(y)\ge s(x)\) and \(d(x,y)\le2k/s(x)\), we have
\(B_{k/s(y)}(y)\subset B_{3k/s(x)}(x)\). Hence for every \(x\in\QH\),
\begin{equation}\label{eq:quantum-x}
\int_{B_{3k/s(x)}(x)}\operatorname{div}\mathcal J_8[u]\ge\varepsilon s(x)^2.
\end{equation}

\subsection{Level-set covering and the energy estimate}
We use \eqref{eq:quantum-x} to estimate the contribution of the
upper level sets of $s$ to the critical integral. Since
$(2n+2)(p+1)=Q$, we have $u^{p+1}=s^Q$. Fix \(R\ge1\), \(a\in\QH\),
and a threshold \(\tau\ge R^{-1}\). Set
\[
s_j=2^j\tau,\quad
E_j=\{x\in B_R(a):s_j\le s(x)<2s_j\},\quad
b_j=(3k+1)/s_j,\qquad j\ge0.
\]
On each nonempty \(E_j\) choose a maximal \(2b_j\)-separated set \(\{x_i\}_{i=1}^{N_j}\). Such sets are finite because the balls \(B_{b_j}(x_i)\) are disjoint, of equal positive measure, and contained in \(B_{R+b_j}(a)\). Maximality gives \(E_j\subset\bigcup_iB_{2b_j}(x_i)\). For an empty \(E_j\), set \(N_j=0\).

Since \(s(x_i)\ge s_j\), we have \(3k/s(x_i)<b_j\).
By \eqref{eq:quantum-x}, the integral of the defect over each
\(B_{b_j}(x_i)\) is at least \(\varepsilon s_j^2\).
These balls are disjoint and lie in \(B_{(3k+2)R}(a)\), since
\(b_j\le (3k+1)R\). Summing gives
\[
N_j\varepsilon s_j^2\le J_a((3k+2)R).
\]
On \(E_j\), we have \(u^{p+1}=s^Q\le(2s_j)^Q\). Using the covering
above and writing $c_d=|B_1|$, we obtain
\begin{equation}\label{eq:layer}
\int_{E_j}u^{p+1}
\le (2s_j)^Q N_jc_d(2b_j)^Q
\le C N_j\le C s_j^{-2}J_a((3k+2)R).
\end{equation}
Summing over \(j\ge0\) and using \(\sum_{j\ge0}2^{-2j}=4/3\) gives
\[
\int_{B_R(a)\cap\{s\ge\tau\}}u^{p+1}
\le C\tau^{-2}J_a((3k+2)R).
\]
On the complementary set, the Morrey bound \eqref{e:morrey} gives
\[
\int_{B_R(a)\cap\{s<\tau\}}u^{p+1}
=\int_{B_R(a)\cap\{s<\tau\}}u\,u^p
\le CR^{2n+2}\tau^{2n+2}.
\]
Combining the two estimates gives a bound uniform in the center,
\begin{equation}\label{eq:budget}
{\int_{B_R(a)}u^{p+1}
\le C\left[R^{2n+2}\tau^{2n+2}+\tau^{-2}J_a((3k+2)R)\right],
\qquad \tau\ge R^{-1}.}
\end{equation}

\subsection{Defect growth and the endpoint}
Suppose \(\mathcal E(D)\) holds with \(D>0\). Since \(\mathcal A_R(a)\subset B_{3R}(a)\), H\"older's inequality, volume growth, and \(Q=4n+6\) give
\begin{align}
R^{-2}\int_{\mathcal A_R(a)}u^{p+1}&\le CR^{D-2},\notag\\
R^{-4}\int_{\mathcal A_R(a)}u^2
&\le R^{-4}\left(\int_{B_{3R}(a)}u^{p+1}\right)^{2/(p+1)}
|B_{3R}(a)|^{1-2/(p+1)}
\le CR^{-2+D(2n+2)/(2n+3)},\notag\\
R^{-6}\int_{\mathcal A_R(a)}u^{3-p}
&\le R^{-6}\left(\int_{B_{3R}(a)}u^{p+1}\right)^{(3-p)/(p+1)}
|B_{3R}(a)|^{1-(3-p)/(p+1)}\notag\\
&\le CR^{-2+D(2n+1)/(2n+3)}.
\label{eq:lowerpowers}
\end{align}
The ratios \(2/(p+1)=(2n+2)/(2n+3)\) and
\((3-p)/(p+1)=(2n+1)/(2n+3)\) yield volume factors of order \(R^2\)
and \(R^4\), respectively. Since $D>0$, both lower powers of $u$
give exponents strictly smaller than $D-2$. Thus the sum of the
three terms in parentheses in \eqref{eq:annular} is bounded by
\(CR^{D-2}\) for \(R\ge1\). Proposition~\ref{p:annuli} gives
\begin{equation}\label{eq:defectbudget}
J_a(R)\le CR^{D-2}.
\end{equation}

If \(0<D<2\), the right-hand side tends to zero. Since \(J_a\) is
nonnegative and nondecreasing, it must vanish identically. If \(D=2\),
then \(J_a\) is bounded and nondecreasing, so \(J_a(2R)-J_a(R)\to0\).
The sum in parentheses in \eqref{eq:annular} remains bounded, and
the squared estimate yields
\[
J_a(R)^2\le C[J_a(2R)-J_a(R)]\longrightarrow0.
\]
Thus \(J_a(R)\equiv0\) also at the endpoint, and continuity and nonnegativity give \(\operatorname{div}\mathcal J_8[u]\equiv0\).

\subsection{Iteration and classification of bounded solutions}
Suppose a nonbubble solution satisfies $\mathcal E(D)$ with $2<D\le2n+2$. Substituting \eqref{eq:defectbudget} at radius $(3k+2)R$ into \eqref{eq:budget} gives
\[
 \int_{B_R(a)}u^{p+1}
 \le C\bigl(R^{2n+2}\tau^{2n+2}+R^{D-2}\tau^{-2}\bigr),
 \qquad R\ge1,\quad \tau\ge R^{-1}.
\]
The contribution from $\{s<\tau\}$ is bounded by the first term,
which increases with $\tau$. The bound for $\{s\ge\tau\}$ decreases
with $\tau$. Equating the two terms gives
\[
 R^{2n+2}\tau^{2n+2}=R^{D-2}\tau^{-2}
 \quad\Longleftrightarrow\quad
 \tau=R^{-1+D/(2n+4)}.
\]
This choice is admissible because $D>0$ and $R\ge1$. Both terms now equal $R^{(n+1)D/(n+2)}$. The bound is uniform in the center, proving $\mathcal E((n+1)D/(n+2))$.

If \(u\) is bounded, then \eqref{e:morrey} gives
\[
\int_{B_R(a)}u^{p+1}\le\|u\|_\infty\int_{B_R(a)}u^p
\le\|u\|_\infty CR^{2n+2}.
\]
This gives the initial bound \(\mathcal E(2n+2)\). If \(u\notin\mathcal B\),
we iterate the improvement until the first index \(k\) with \(D_k\le2\).
The preceding argument gives \(\operatorname{div}\mathcal J_8[u]\equiv0\).
Theorem~\ref{t:rigidity} then implies \(u\in\mathcal B\), a contradiction.
This proves Theorem~\ref{thm:descent}.

\subsection{Classification of entire solutions}\label{s:global}
We can now remove the boundedness assumption and complete the proof
of Theorem~\ref{thm:intro-classification}. The last step uses the
isolation theorem once more.

\begin{mthm}\label{t:classification}
Let $n\ge1$. Every smooth positive entire solution of \eqref{e:pde}
on $\QH$ is a standard bubble of the form \eqref{e:finalbubble}.
In particular, it is bounded and belongs to $L^{p+1}(\QH)$.
\end{mthm}
\begin{proof}[Proof of Theorem~\ref{t:classification}]
By Theorem~\ref{thm:descent}, it suffices to rule out an unbounded
solution \(u\). Suppose such a solution exists. Set
\(s=u^{1/(2n+2)}\) and choose \(x_j\) with \(s(x_j)\ge j^2\).
Applying Lemma~\ref{lem:doubling} with \(k=j\), we obtain \(a_j\) such that
\[
s(a_j)\ge j^2,\qquad
s\le2s(a_j)\quad\text{on }B_{j/s(a_j)}(a_j).
\]
Set \(\mu_j=s(a_j)^{-1}\le j^{-2}\) and \(v_j=T_{a_j,\mu_j}u\). Then
\[
v_j(e)=1,\qquad0<v_j\le2^{2n+2}\text{ on }B_j(e).
\]
Each \(v_j\) is a smooth positive entire solution.
By Proposition~\ref{p:compact}, a subsequence converges locally
smoothly to a bounded positive entire solution \(v_\infty\).
Theorem~\ref{thm:descent} identifies \(v_\infty\) as a bubble.
By Theorem~\ref{t:isolation}, every sufficiently late term of the
subsequence is itself a bubble. Undoing just one of these rescalings
in \eqref{e:bubbleaction} shows that \(u\) is a bubble of fixed positive
scale and hence bounded, a contradiction.

Finally, \eqref{e:finalbubble} gives
\(\sup U_{a,\lambda}=[16n(n+1)]^{n+1}\lambda^{-2n-2}<\infty\).
The function \(U_0^{p+1}\) is bounded on compact sets and satisfies
\(U_0^{p+1}\le C\rho^{-2Q}\) for \(\rho\ge1\). Each dyadic annulus
of inner radius \(2^k\), \(k\ge0\), contributes at most \(C2^{-kQ}\)
to its integral. Thus \(U_0^{p+1}\) is integrable. The change of
variables \(\xi=a\circ\delta_\lambda z\) preserves the critical
integral because \(Q=(2n+2)(p+1)\). Each standard bubble solves
\eqref{e:pde} by the translation and dilation invariance described
in Section~\ref{sec:preliminaries} and the equation for $U_0$.
\end{proof}

\section*{Acknowledgments}
The first author is supported by the National Natural Science
Foundation of China (Grant No.~12571127).

\section*{Conflict of interest}
The authors declare that they have no conflict of interest.

\section*{Declaration on the use of AI tools}
The authors used AI tools to improve the writing and to assist in
checking the precision of the mathematical statements and 
the proofs. The authors reviewed all statements and
proofs and take full responsibility for the content of the manuscript.

\renewcommand{\bibsection}{\section*{\refname}\addcontentsline{toc}{section}{\refname}}
\bibliographystyle{amsplain}
\bibliography{LiShi-20261212}

\bigskip
\begingroup
\small
\noindent
\begin{minipage}{\linewidth}
  \textbf{Jungang Li}\\
  School of Mathematical Sciences, University of Science and Technology of China\\
  Hefei 230026, The People's Republic of China\\
  \textit{E-mail address:} \href{mailto:jungangli@ustc.edu.cn}{\nolinkurl{jungangli@ustc.edu.cn}}
\end{minipage}\par
\medskip
\noindent
\begin{minipage}{\linewidth}
  \textbf{Binyan Shi}\\
  School of Mathematical Sciences, University of Science and Technology of China\\
  Hefei 230026, The People's Republic of China\\
  \textit{E-mail address:} \href{mailto:shi.binyan@mail.ustc.edu.cn}{\nolinkurl{shi.binyan@mail.ustc.edu.cn}}
\end{minipage}\par
\endgroup

\end{document}